\documentclass[11pt]{article}

\usepackage[T1]{fontenc}
\usepackage[utf8]{inputenc} 
\usepackage{lmodern}
\usepackage{soul}
\usepackage{microtype}
\usepackage[a4paper,margin=1in]{geometry}
\usepackage{setspace}
\usepackage{comment}
\usepackage{amsmath,amssymb,amsthm,mathtools}
\usepackage{dsfont}
\usepackage{mathrsfs}
\usepackage{bm}
\usepackage{enumitem}

\usepackage[T1]{fontenc}
\usepackage[utf8]{inputenc} 
\usepackage{lmodern}
\usepackage{microtype}
\usepackage[a4paper,margin=1in]{geometry}
\usepackage{setspace}
\usepackage{amsmath,amssymb,amsthm,mathtools}
\usepackage{aliascnt}
\usepackage{mathrsfs}
\usepackage{bm}
\usepackage{enumitem}

\usepackage{graphicx}
\usepackage{booktabs}
\usepackage{xcolor}
\usepackage[
  colorlinks=true,
  linkcolor=blue!50!black,
  citecolor=blue!50!black,
  urlcolor=blue!50!black
]{hyperref}
\usepackage[capitalise]{cleveref}
\usepackage{comment}
\theoremstyle{plain}
\newtheorem{theorem}{Theorem}[section]

\newaliascnt{lemma}{theorem}
\newtheorem{lemma}[lemma]{Lemma}
\aliascntresetthe{lemma}

\newaliascnt{proposition}{theorem}
\newtheorem{proposition}[proposition]{Proposition}
\aliascntresetthe{proposition}

\newaliascnt{corollary}{theorem}
\newtheorem{corollary}[corollary]{Corollary}
\aliascntresetthe{corollary}

\theoremstyle{definition}

\newaliascnt{definition}{theorem}
\newtheorem{definition}[definition]{Definition}
\aliascntresetthe{definition}

\newaliascnt{example}{theorem}

\aliascntresetthe{example}

\newaliascnt{problem}{theorem}

\aliascntresetthe{problem}

\newaliascnt{assumption}{theorem}
\newtheorem{assumption}[assumption]{Assumption}
\aliascntresetthe{assumption}

\theoremstyle{remark}

\newaliascnt{remark}{theorem}
\newtheorem{remark}[remark]{Remark}
\aliascntresetthe{remark}

\newcommand{\EE}{\mathbb{E}}

\newcommand{\NN}{\mathbb{N}}

\newcommand{\PP}{\mathbb{P}}
\newcommand{\QQ}{\mathbb{Q}}
\newcommand{\RR}{\mathbb{R}}

\newcommand{\ee}{\varepsilon}

\newcommand{\AAA}{\mathcal{A}}

\newcommand{\CCC}{\mathcal{C}}

\newcommand{\EEE}{\mathcal{E}}
\newcommand{\FFF}{\mathcal{F}}

\newcommand{\LLL}{\mathcal{L}}
\newcommand{\MMM}{\mathcal{M}}

\newcommand{\comm}[1]{\textcolor{red}{#1}}

\DeclareMathOperator{\supp}{supp}

\title{On propagation of (strong-)convexity by real martingale diffusions }
\author{Julio Backhoff, Armand Ley, Clara Unterberger}
\author{
    Julio Backhoff\thanks{\texttt{julio.backhoff@univie.ac.at}},
    Armand Ley\thanks{\texttt{armand.ley@univie.ac.at}},
    Clara Unterberger\thanks{\texttt{clara.unterberger@univie.ac.at}}
}
\date{\today}

\begin{document}

\maketitle
\begin{abstract}
    Martingale diffusions on the real line propagate convexity: the expected value of a convex function of the process at a given time is a convex function of its starting point. This well-known fact is for instance important in mathematical finance, as it leads to comparison results for option prices and strategies.  In this article we recover this propagation of convexity result via an elementary probabilistic approach based on Erlang's method of stages. In fact, for regular functions the same arguments allow us to compute the second derivative of the expected value with respect to the starting point, in turn yielding various propagation of strong convexity results which seem to be novel.
\end{abstract}


\section{Introduction}
Given a convex function $f:\mathbb{R}\to\mathbb{R}$ and a real-valued  martingale diffusion $(M^x_t)_{t\in \mathbb{R}_+}$, where throughout we convene that $M^x_0:=x$, propagation of convexity means that the function
$$x\mapsto P_tf(x):=\mathbb{E}[f(M^x_t)]$$
is convex for every time $t$. That is, the convexity of $f(\cdot)=P_0f$ is preserved, or propagated, to all positive times. this result has been rediscovered multiple times over the years. 
Rather than explaining the history behind this phenomenon, chronologically, we emphasize the various tools that have been employed to prove this fact. The following is surely not an exhaustive and precise list: 

\begin{itemize}
    \item Probabilistic arguments: based on stochastic flow techniques (\cite{ElJeSh98}), or based on the Dubins-Schwarz Theorem and coupling techniques (\cite{Ho98c},\cite{JaTy03});
    \item Analytic arguments: based on PDE arguments (\cite{AlLaLi97},\cite{LiMu06});  
    \item Hybrid arguments: PDEs and the Feynman-Kac representation (\cite{BeGrWi96}), or based on semigroups and probabilistic potential theory for the time-homogeneous case (\cite{Ma99}).
\end{itemize}

In terms of (partial) extensions, we remark that \cite{AlLaLi97,LiMu06} also establish propagation of convexity for PDEs that do not necessarily arise from a martingale diffusion, and cover certain higher-dimensional cases. Further (partial) extensions can be found in \cite{EkTy09} for strict local martingales, \cite{BeRu07} for L{\'e}vy processes, \cite{RoTo97} for stochastic volatility models, \cite{GuMo02} for semimartingales, \cite{ScSt07,JoPa23} for path-dependent convex functions, \cite{LiPa23} for non-linear Markov processes.

The purpose of the article is twofold. First, we propose an elementary probabilistic proof of propagation of convexity that does not rely on stochastic flow techniques, coupling techniques,  probabilistic potential theory per se, nor PDE methods. Second, we provide a quantitative counterpart to the previous propagation result by showing that the very same argument allows us to compute $(P_tf)''$ under some regularity and growth assumptions on $f$, from which explicit estimates on the moduli of strong convexity follow. The latter quantitative results are novel, to the best of our knowledge.

\paragraph{Description of the approach and qualitative result}

Our method of proof consists in two main steps:
\begin{enumerate}
    \item We first settle the case when $M$ is time-homogeneous;
    \item Then we show that convexity propagates when the volatility coefficient of $M$ is piecewise constant in time, and from there to the general case.
\end{enumerate}

At a formal level, the reason why Step 1 works is that one \emph{expects} the above-defined function $P_\cdot f(\cdot)$ to satisfy the Kolmogorov backward equation, that is, the differential identity
$$\partial_t P_tf(x)=\frac{\sigma^2(x)}{2}(P_tf)''(x),$$
where $\sigma(\cdot)$ is the volatility coefficient of the martingale. Since $f(M^x_t)$ is a submartingale if $f$ is convex, the l.h.s.\ in this identity is non-negative. Hence, if $\sigma^2(\cdot)>0$, the above identity shows $(P_tf)''$ is non-negative, i.e.,  $P_tf$ is indeed convex for each $t>0$. 

To make this rigorous, while remaining as probabilistic as possible in spirit, we follow a different approach, that is close to Erlang's method of stages from queuing theory. Fixing a deterministic time $T>0$, we define $T_n$ as the sum of $n$ i.i.d.\ random variables with exponential law with parameter $n/T$, which are also independent from $M$. As $\mathbb E[T_n]=T$ and $\textrm{Var}(T_n)=T^2/n$, we get $T_n \to T$, which we use to show $$R^n_{n/T}f(x):=\mathbb{E}[f(M^x_{T_n})] \to \mathbb{E}[f(M^x_{T})] = P_Tf(x).$$ As convexity is closed with respect to pointwise convergence, this reduces the proof of propagation of convexity to the proof of convexity of $R^n_{n/T}f$ for all $n$. By a simple induction argument relying on the Markov property, we are left with the proof of the convexity of $R_\lambda(x):=\mathbb{E}[f(M^x_{\tau})]$, where $\tau$ is any exponentially distributed random variable with parameter $\lambda$ independent from $M$. Then, at least formally, $R_\lambda f$ satisfies the resolvent equation, that is, the \emph{ordinary} differential equation
\begin{equation}\label{eq:res_Intro}
    \frac{\sigma^2(x)}{2}(R_\lambda)''(x)=\lambda(R_\lambda f(x)-f(x)), \qquad x \in \RR.
\end{equation}
Since $R_\lambda f\geq f$ by the Jensen inequality, convexity of $u$ follows immediately. That $u$ indeed satisfies \cref{eq:res_Intro} is standard; we provide a short self-contained proof in the appendix.

Unlike the first step, Step 2 requires no new idea at this level. A volatility coefficient piecewise constant in time makes $M$ a concatenation of time-homogeneous martingale diffusions, so that the result of the first step can be propagated backwards through the pieces via the tower property. A  general volatility coefficient is then approximated by its local averages in time: as convexity is a closed property it passes to the limit and proves propagation of convexity for general coefficients. Lastly, in \cref{thm:final_propagation}, we prove propagation of convexity for any convex $f: \RR \to \RR$, as soon as $\sigma$ is jointly measurable, uniformly Lipschitz in space, and $\sup_{0\le t \le T }\sigma(t,0)$ is finite for all $T>0$.

\paragraph{A quantitative counterpart}

Under additional assumptions on $f$, the same method allows us to explicitly compute $(P_tf)''$, therefore providing a quantitative counterpart to propagation of convexity. In the time-homogeneous case, we rely on the resolvent equation and an easy induction step to show, that $(R^n_{n/T}f)''(x) = \EE\left[\frac{\sigma^2(M_{T_n}^x)}{\sigma^2(x)} f''(M_{T_n}^x)\right]$, for all $n\ge 1$. We then take the limit, which yields
\begin{equation}\label{eq:explicit_hom_intro}
    (P_tf)''(x) = \EE\left[\frac{\sigma^2(M_{t}^x)}{\sigma^2(x)} f''(M_{t}^x)\right], \qquad x\in \RR.
\end{equation}
In this form, the identity is not new: it is e.g.\ recorded in \cite[Chapter 7]{ReYo99}. In \cref{lem:computation_curvature_hom}, we prove that \cref{eq:explicit_hom_intro} holds for $f$ twice continuously differentiable, with polynomial growth such that $\sigma^2 f''$ also has polynomial growth, as soon as $\sigma$ is Lipschitz continuous and strictly positive. 

We apply \cref{eq:explicit_hom_intro} to prove results on propagation of strong convexity. Given $\rho \in \RR$ and $g: \RR \to \RR$, we recall that $g$ is called $\rho$-semiconvex if $x \mapsto g(x)-\rho x^2/2$ is convex; when $g$ is twice continuously differentiable this corresponds to the inequality $g''\ge \rho$. When $\rho >0$, we speak instead of strong convexity. Using the above identity, one immediately obtains that, if $f$ is $\mu$-strongly convex and one can find $c(t) \in \RR$ such that 
\begin{equation}\label{eq:bound_intro}
    \EE\left[\frac{\sigma^2(M_{t}^x)}{\sigma^2(x)}\right] \ge c(t),
\end{equation}
then $P_t f$ is $[\mu c(t)]$-semiconvex. If $\inf \sigma^2$ is strictly positive and  $\sup \sigma^2$ is finite, this shows $P_tf$ is $\left[\mu \frac{\inf \sigma^2}{\sup \sigma^2}\right]$-strongly convex. {This means that strong convexity is propagated, but there is an immediate deterioration of the modulus of strong convexity after time zero. However, if we additionally require that $\sigma^2$ is $\rho$-semiconvex, then by the Itô isometry combined with a Grönwall argument \eqref{eq:bound_intro} holds with $c(t) = \exp( \frac\rho2 t)$, which in turn proves that $P_tf$ is $\mu e^{\frac \rho 2 t}$-strongly convex. In our final result for the time-homogeneous case,} \cref{cor:strong_convexity}, we extend these propagation of strong convexity statements to non-regular situations where \cref{eq:explicit_hom_intro} may fail.

For a volatility coefficient piecewise constant in time, propagating \cref{eq:explicit_hom_intro} backward through the pieces also leads to an explicit formula. As for the qualitative statement, one can then approximate a general time-inhomogeneous volatility coefficient by a volatility coefficients piecewise constant in time and pass to the limit to prove that, under suitable assumptions on $\sigma^2$, it holds
\begin{equation}\label{eq:explicit_inhom_intro}
    (P_Tf)''(x) = \EE\left[ \frac{\sigma^2(T,M_T^x)}{\sigma^2(0,x)} f''(M_T^x) \exp\left({- \int_0^T \partial_t \log \sigma^2(t,M_t^x) dt}\right) \right].
\end{equation}
We are not aware of whether this fact has been obtained before. As in the time-homogeneous case, this formula yields explicit strong convexity results. For illustrative purposes, we show in \cref{prop:propagate_inhomo_strong} that if $f$ is $\mu$-strongly convex and $\sigma^2(t,\cdot)$ is $\rho(t)$-semiconvex for all $t \in [0,T]$, then $P_Tf$ is $\left[\mu\exp\left( \frac12\int_0^T \rho(t) dt\right)\right]$-strongly convex.  

\paragraph{Structure of the article}
In \cref{sec:homog_case} we present all results pertaining to the time-homogeneous case, and in \cref{sec:inhomog_case} the time-inhomogeneous case. Although not the core subject of the article, we included in \cref{sec:comparison_vols} a sketch of a proof of a related result (concerning the comparison in convex order of martingale diffusions on the line with ordered volatility coefficients), since it also displays nicely our strategy of first settling the time-homogeneous case and then passing to the limit for suitably obtained piecewise time-homogeneous approximations. We finish the paper with an appendix where we derive the resolvent equation for the convenience of the reader.

\section{Time-homogeneous Case}\label{sec:homog_case}
Let $(\Omega,\FFF,(\FFF_t)_{t\geq0},\PP)$ be a filtered probability space satisfying the usual conditions and supporting a Brownian motion $B=(B_t)_{t\geq0}$. Assume  $\sigma:\RR\to[0,+\infty)$ is strictly positive and Lipschitz continuous, i.e. there exists a finite constant $L_{\sigma}$ such that
\begin{equation}\label{eq:Lipschitz_constant_sigma_hom}
    |\sigma(x)-\sigma(y)| \le L_\sigma |y-x|, \qquad (x,y) \in \RR^2.
\end{equation}
Under these assumptions, it is well-known that, for all $x \in \RR$, the SDE
\begin{equation}\label{eq:Lipschitz_assumption_sigma}
    \begin{cases*}
    dM_t^x = \sigma(M_t^x)dB_t\\
    M_0^x = x
    \end{cases*}
\end{equation}
admits a unique solution (see e.g.\ \cite[Theorem 3.17]{PR14}), which will be denoted $M^x$ throughout this section. Moreover for any given $p \ge 1$, for all constant $L_\sigma$ satisfying \cref{eq:Lipschitz_constant_sigma_hom} there exists a constant $C_p$ depending only on $L_\sigma$, $\sigma(0)$ and $p$ such that: 
\begin{equation}\label{eq:lin_growth_power}
    \EE[|M^x_t|^p]\leq e^{C_pt}(1+|x|^p), \quad  (x,t) \in \RR \times [0,+\infty),  
\end{equation}
and
\begin{equation}\label{eq:lipschitz_cont_power}
    \EE[|M^x_t-M_t^y|^p]\leq e^{C_p t}|x-y|^p, \quad (x, y, t) \in \RR \times \RR \times [0,+\infty).
\end{equation}
For a proof of \cref{eq:lin_growth_power} and \cref{eq:lipschitz_cont_power}, we refer to \cite[Equation (3.16)(a)]{PR14} and \cite[Equation (3.18)]{PR14}, respectively. 

We now fix some notation. Given a map $f$, a parameter $\lambda >0$ and a family of i.i.d.\ exponentially distributed random variables $(\tau_k)_{k\geq 1}$ with parameter $\lambda$ independent of $B$, we define the maps $R_\lambda$, $R_\lambda^n$ and $P_t$ by:
\begin{equation}\label{eq:important_maps}
    R_\lambda^n f (x ) = \EE[f(M_{\tau_1 + \dots + \tau_n}^x)], \qquad R_\lambda f (x) = \EE[f(M_{\tau_1}^x)], \qquad P_tf(x) = \EE[f(M_t^x)].
\end{equation}
Given $p\ge 1$, $f$ is said to have $p$-growth if there exists a constant $C>0$ such that $|f(x)|\le C(1+|x|^p)$. For such a function we denote the optimal growth constant by $C_f := \sup_{x\in \RR} (1+|x|^p)^{-1}|f(x)|$. We say that $f$ has polynomial growth if $f$ has $p$-growth for some $p\ge 1$. For any random variable $X$, we denote by $\LLL(X)$ its law. 
\begin{lemma}\label{lem:quadr_growth_u}
    Let $p\ge 1$, $\lambda>C_{2p}$ and $n\ge 1$. If $f$ is continuous with $p$-growth, then $R_\lambda^n f$ is still continuous with $p$-growth. We have \begin{equation}\label{eq:quadratic_growth_iterates}
        R_\lambda^n (f^2)(x) \le 2C_f^2\left(1 +\left[\frac{\lambda}{\lambda- C_{2p}}\right]^n(1+|x|^{2p})\right),\qquad x \in \RR
    \end{equation}
    and     \begin{equation}\label{eq:non_squared_quadratic_growth_iterates}
        |R_\lambda^n f (x)| \le 2C_f
  \Big[\tfrac{\lambda}{\lambda-C_{2p}}\Big]^{n/2}\big(1+|x|^p\big),
  \qquad x\in\mathbb{R}.
    \end{equation}
\end{lemma}
\begin{proof}
    By \cref{eq:lin_growth_power} and the elementary inequality $(u+v)^2 \le 2(u^2 + v^2)$, for all $t \ge 0$,
    \begin{equation}\label{eq:preli_bound_R_bis}
        \EE[f(M_{t}^x)^2] \le \EE[C_f^2 (1+|M_{t}^x|^p)^2] \le 2 C_f^2(1+ \EE[|M_t^x|^{2p}]) \le 2 C_f^2\left(1+e^{C_{2p}t}(1+|x|^{2p})\right).
    \end{equation}
   As $\lambda > C_{2p}$ and $T_n := \tau_1 + \dots + \tau_n$ follows a gamma distribution with scale parameter $\lambda$ and shape parameter $n$, we get $\EE[e^{C_{2p}T_n}] = \left[\frac{\lambda}{\lambda- C_{2p}}\right]^n$. Integrating \cref{eq:preli_bound_R_bis} with respect to $\LLL(T_n)$ yields \cref{eq:quadratic_growth_iterates}.
   
   The proof of \cref{eq:non_squared_quadratic_growth_iterates} then follows from \cref{eq:quadratic_growth_iterates} via the Jensen inequality and the elementary inequality $\left(1+|x|^{2p}\right)^{1/2}\le 1+|x|^p$.

   To show continuity, let $x\in\mathbb{R}$ and $(x_k)_{\geq 1}$ be a sequence of real numbers
converging to $y$. By \cref{eq:lin_growth_power}, $M_t^{x_k} \to M_t^x$ in $L^p$, so $f(M_t^{x_k}) \to f(M_t^{x})$. As $f(M_{t}^{x_k})_{k \ge 1}$ is bounded in $L^2$ by \cref{eq:preli_bound_R_bis}, $\EE[|f(M_t^x)-f(M_{t_k}^x)|^2] \to 0.$ Now, by \cref{eq:preli_bound_R_bis}, $$\EE[|f(M_t^x)-f(M_{t}^{x_k})|] \le \sqrt{2\EE[f(M_{t_k}^x)^2 + 2 f(M_{t_k}^{x_k})^2]} \le 2\sqrt2  C_f (1+R^{2p})^{1/2} e^{C_{2p}t/2},$$
where $R = \max(\sup_k |x_k|,x)$. As $\lambda > C_{2p}> C_{2p}/2$, the right-hand side is $\LLL(T_n)$ integrable and dominated convergence yields $\EE[|f(M_{T_n}^x)-f(M_{T_n}^{x_k})|] \to 0$, which in turn proves continuity.  
\end{proof}

\begin{lemma}\label{lem:resolvant}
    Let $f$ be continuous with $p$-growth and $\lambda > C_{2p}.$ Then $R_\lambda f$ is twice continuously differentiable and satisfies the ordinary differential equation
    \begin{equation}\label{eq:resolvant_ODE}
        (R_{\lambda} f)''(x) =\frac{2\lambda}{\sigma^2(x)}(R_\lambda f(x)-f(x)), \qquad  x\in \RR.
    \end{equation}
\end{lemma}

\begin{remark}
    \cref{eq:resolvant_ODE} is known as the resolvent equation and it is well-known when $f$ is bounded. For completeness we provide a proof in the appendix.
\end{remark}

\begin{lemma}\label{lem:pointwise_lim}
    If $f$ is continuous with polynomial growth, then $R^n_{n/t}f$ converges pointwise to $P_tf.$
\end{lemma}

\begin{proof}
    Given a family $(\tau_k)_{k\ge 1}$ of i.i.d.\ exponentially distributed random variables with parameter $1/t$ that are independent of $B$, define $T_n := n^{-1}(\tau_1 + \dots + \tau_n)$. We have to show 
    \begin{equation}\label{eq:convergence_Erlang}
        \lim_{n\to\infty} \EE[ f(M^x_{T_n} )] = \EE[ f(M^x_t )],\qquad x \in \RR.
    \end{equation}
    By the strong law of large numbers, $T_n \to t$ almost surely. As $f$ and $t\mapsto M_t^x$ are continuous, this yields $f(M^x_{T_n})\to f(M_t^x)$ almost surely. Now, if $p$ is such that $f$ has $p$-growth, by \cref{eq:quadratic_growth_iterates}
    $$
        \EE[ f(M^x_{T_n} )^2] \leq 2C_f^2\left(1 +\left[\frac{1}{1- \frac{C_{2p}t}n}\right]^n(1+x^{2p})\right) \rightarrow 2C_f^2(1+e^{C_{2p}t}(1+|x|^{2p})).
    $$
    In particular, $(f(M_{T_n}^x))_{n\ge 1}$ is bounded in $L^2$ and therefore uniformly integrable. Together with the convergence $f(M^x_{T_n})\to f(M_t^x)$ in probability, this proves \cref{eq:convergence_Erlang}.
\end{proof}

We are now in position to prove propagation of convexity for homogeneous diffusions.

\begin{theorem}\label{thm:propagation_hom}
    If $f$ is convex with polynomial growth, then $P_tf$ is also convex with polynomial growth.
\end{theorem}

\begin{proof}
    By \cref{lem:pointwise_lim} and the convexity of a pointwise limit of convex functions, it suffices to show that $R^n_{\lambda}f$ is convex for any $\lambda >C_{2p}$ and $n\ge 1$. We start by showing  $$R^n_{\lambda}f(x)=R_{\lambda} (R^{n-1} _{\lambda}f)(x), \qquad  x \in \RR.$$ Given a family $(\tau_k)_{k\ge 1}$ of i.i.d.\ exponentially distributed random variables with parameter $\lambda$ that are independent of $B$, the independence of $T_{n-1} := \tau_1+...+\tau_{n-1}$ and $\tau_n$ together with the Markov property yields
    \begin{align*}
       R^n_{\lambda}f(x)&= \int_0^{+\infty}\int_0^{+\infty} \EE\left[ f(M^x_{t+h})\right] \,d\LLL(T_{n-1})(t)\,d\LLL(\tau_n)(h)\\
       &= \int_0^{+\infty}\int_0^{+\infty} \EE\left[\left.\EE\left[ f(M^y_{t})\right]\right|_{y=M_h^x} \right]\,d\LLL(T_{n-1})(t)\,d\LLL(\tau_n)(h)\\
       &=\EE\left[\left.\EE\left[ f(M^y_{T_{n-1}})\right]\right|_{y=M_{\tau_n}^x} \right]\\
       &=\EE\left[ R^{n-1}_{\lambda}f(M_{\tau_n}^x) \right]\\
       &= R_{\lambda} (R^{n-1} _{\lambda}f)(x).
   \end{align*}
    By induction, we are left to prove that for any convex $g$ with polynomial growth, $R_\lambda g$ is also convex with polynomial growth. For such $g$, by \cref{lem:resolvant} and the Jensen inequality, $$(R_{\lambda}g)''(x)=\frac{2\lambda}{\sigma^2(x)}(R_{\lambda}g(x)-g(x)) = \frac{2\lambda}{\sigma^2(x)}(\EE(g(M_{\tau_1}^x)-g(\EE(M_{\tau_1}^x))\geq 0,$$ which shows $R_\lambda g$ is convex. The growth condition then follows from \cref{lem:quadr_growth_u}, and the growth condition from \cref{eq:lin_growth_power}.
\end{proof}

We now prove the quantitative counterpart of \cref{thm:propagation_hom}. Using the exact same approximation method, one can explicitly compute the second derivative of $P_t f$ under some additional assumptions on $f$.

\begin{definition}
    We say that a map $f$ is admissible for $\sigma$ if it is twice continuously differentiable and both $f$ and $\sigma^2f''$ have polynomial growth. We denote by $\AAA_\sigma$ the set of admissible maps for $\sigma$. If there is no ambiguity we omit specifying $\sigma$.
\end{definition}

We start by computing the second derivative of $R_\lambda f$.
\begin{lemma}\label{lem:formula_explicit_res}
    Let $p \ge 1$ and let $f\in\AAA_\sigma$. If $\lambda > C_{2p}$, then $R_\lambda f $ is also admissible for $\sigma$ and 
    \begin{equation}\label{eq:res_modified}
        (R_\lambda f)''(x) = \EE\left[\frac{\sigma^2(M_\tau^x)}{\sigma^2(x)}f''(M_\tau^x)\right].
    \end{equation}
\end{lemma}

\begin{proof}
    Let $t>0$. We start by showing that $X_t := \int_0^t f'(M_s^x)\sigma(M_s^x) d B_s$ is a true martingale.
    By the Itô formula, it holds
    \begin{equation}\label{eq:Itô_quant_hom}
        f(M_t^x) = f(x) + \int_0^t f'(M_s^x)\sigma(M_s^x) d B_s + \frac 12 \int_0^t f''(M_s^x) \sigma^2(M_s^x)ds.
    \end{equation}
    It holds, that 
    \begin{align*}
        \sup_{s \le t}|X_s| &\le |f(x)| + \sup_{s\le t} |f(M_s^x)|+ \frac12 \int_0^t |f''(M_s^x)|\sigma^2(M_s^x) ds\\
        &\le |f(x)| + C_f\left(1+\sup_{s\le t} |M_s^x|^{p}\right) + C_{\sigma^2f''}\frac t2\left[1+ \sup_{s\le t} |M_s^x|^{p}\right],
    \end{align*}
    where $C_f<\infty$ and $C_{\sigma^2f''} <\infty$ by assumption. Now, as $M^x_\cdot$ is a martingale, the Doob inequality yields $\EE\left[\sup_{s\le t}|M^x_s|^p\right]\ \le\left(\frac{p}{p-1} \right)^p \,\EE\left[|M^x_t|^p\right]< +\infty.$ Thus, $X$ is a local martingale such that $\EE\left[\sup_{s\le t}|X_s|\right]$ is finite and therefore a true martingale. 
    
    This allows us to take the expectation in \cref{eq:Itô_quant_hom}, which together with Fubini yields
    \begin{equation}\label{eq:integrated_Itô}
       \EE[f(M_t^x)] = f(x) + \frac12 \int_0^t\EE\left[   (\sigma^2 f'')(M_s^x)\right]\,ds. 
    \end{equation}
    Now, by \cref{eq:resolvant_ODE}
    \begin{align*}
        \sigma^2(x) (R_\lambda f)''(x) = 2 \lambda \EE[f(M_\tau^x)-f(x)] = 2\lambda^2 \int_0^{+\infty} e^{-\lambda t}\EE[f(M_t^x)-f(x)]dt,
    \end{align*}
    which combined with \cref{eq:integrated_Itô} and Fubini yields
    \begin{align*}
        \sigma^2(x) (R_\lambda f)''(x) &= \lambda^2  \int_0^{+\infty} e^{-\lambda t} \int_0^t \EE\left[  (\sigma^2 f'')(M_s^x)\right] ds\,  dt \\ &= \int_0^{+\infty} \EE\left[  (\sigma^2 f'')(M_s^x)\right]  \int_s^{+\infty} \lambda^2 e^{-\lambda t} \,dt\,ds \\
        &= \EE[(\sigma^2f'')(M_\tau^x)],
    \end{align*}
    which in turn proves \cref{eq:res_modified}. 
    
    By \cref{lem:quadr_growth_u}, $R_\lambda f$ has polynomial growth. Similarly, as $\sigma^2 f''$ has polynomial growth and \cref{eq:res_modified} reads $\sigma^2(x) (R_\lambda f)''(x) = R_\lambda (\sigma^2 f'')(x)$ \cref{lem:quadr_growth_u} shows $\sigma^2(R_\lambda f)''$ has polynomial growth, which concludes.
\end{proof}

\begin{lemma}\label{lem:computation_curvature_hom}
    Let $f \in \AAA$. Then $P_tf \in \AAA$ and for all $x \in \RR$,
    \begin{equation}\label{eq:computation_curvature_hom}
        (P_t f)''(x) = \EE\left[\frac{\sigma^2(M_t^x)}{\sigma^2(x)} f''(M_t^x)\right].
    \end{equation}
\end{lemma}

\begin{proof}
    Let $p$ be such that $f$ and $\sigma^2 f''$ have $p$-growth. We start by proving by induction that for all $\lambda> C_{2p}$ and $x\in \RR$, 
    \begin{equation}\label{eq:induction_assumption}
        \sigma^2(x) (R_\lambda^n f)''(x) = R_\lambda^n (\sigma^2 f'')(x), \qquad  n\ge 1.
    \end{equation}
    The case $n = 1$ corresponds to \cref{lem:formula_explicit_res}. We now assume \cref{eq:induction_assumption} holds and want to show it for $n+1$ instead of $n$. As seen in the proof of \cref{thm:propagation_hom}, for any map $g$ with $p$-growth, $R_\lambda^{n+1} g (x) = R_\lambda(R_\lambda^n g)(x)$. A similar computation yields  $R_\lambda^{n+1} f (x) = R_\lambda^{n} (R_\lambda f)(x).$ By \cref{lem:formula_explicit_res} applied to $h := R_\lambda^nf$ and \cref{eq:induction_assumption}, we have
    \begin{equation*}
        \sigma^2(x) (R_\lambda^{n+1}f)''(x) = \sigma^2(x) (R_\lambda h)''(x) = R_\lambda(\sigma^2h'')(x) = R_\lambda (R_\lambda^n(\sigma^2 f''))(x)= R_\lambda^{n+1}(\sigma^2f'')(x),
    \end{equation*}
    which concludes the induction and proves \cref{eq:induction_assumption}. 
    
    We are now in position to prove \cref{eq:computation_curvature_hom}. Given $n\ge 1$, as $\sigma^2 f''$ is continuous with polynomial growth, $R_{n/t}^n (\sigma^2f'')$ is continuous with polynomial growth by \cref{lem:quadr_growth_u}. By \cref{eq:induction_assumption}, $R_\lambda^n f$ is twice continuously differentiable and the Taylor formula with integral remainder gives 
    \begin{equation}\label{eq:Taylor_resolvant}
        R_{n/t}^n f (x) = R_{n/t}^nf(0) + (R_{n/t}^n f)'(0) x + \int_0^x(x-y)\frac{R_{n/t}^n(\sigma^2 f'')(y)}{\sigma^2(y)} dy.
    \end{equation}
    By \cref{lem:quadr_growth_u}, for all $y \in [0,x],$
    \begin{equation}
       |R_{n/t}^n (\sigma^2f'') (y)| \le 2C_{\sigma^2f''}
  \left[\frac{n/t}{n/t-C_{2p}}\right]^{n/2}\big(1+|y|^p\big) \to 2C_{\sigma^2f''}
  e^{C_{2p}t/2}\big(1+|y|^p\big)
  \qquad x\in\mathbb{R}.
    \end{equation}
    As $\inf_{y \in [0,x]}\sigma^2(y)$ is strictly positive, together with \cref{lem:pointwise_lim}, this shows that the dominated convergence theorem applies: $$\int_0^x(x-y)\frac{R_{n/t}^n(\sigma^2 f'')(y)}{\sigma^2(y)} dy\to \int_0^x(x-y)\frac{P_t(\sigma^2 f'')(y)}{\sigma^2(y)} dy.$$
    As $R_{n/t}^n f(y) \to P_t f(y)$, passing to the limit in \cref{eq:Taylor_resolvant} for $x=1$ yields $$(R_{n/t}^nf)'(0) \to  (P_tf)(1) - (P_tf)(0) - \int_0^1 (1-y) \frac{ P_t(\sigma^2 f'')(y)}{\sigma^2(y)} dy =:b.$$
    Passing to the limit in \cref{eq:Taylor_resolvant}, we obtain 
    $$P_t f (x) = P_t f(0) + (P_t f)'(0) x + \int_0^x(x-y)\frac{P_t(\sigma^2 f'')(y)}{\sigma^2(y)} dy.$$
    In order to differentiate this equality we need to verify that the integrand is continuous. Let $x_n \to x$. Since $\sigma^2>0$, we need to prove that $x\mapsto \EE[\sigma^2(M_t^x)f''(M_t^x)]$ is continuous. By  \cref{eq:lipschitz_cont_power}, we have 
    \begin{equation*}
        \mathbb{E}\left[|M^{x_n}_t-M^{x}_t|^2\right]\ \le\ e^{C_2t}|x_n-x|^2.
    \end{equation*}
    In particular, $M_t^{x_n} \to M_t^x$ in probability. By continuity of $f''$ and $\sigma^2$ we have
    $
        \sigma^2(M_t^{x_n}) f''(M_t^{x_n}) \to \sigma^2(M_t^{x}) f''(M_t^x)
    $
    in probability. Since $\sigma^2f''$ has $p$-th growth and \eqref{eq:lin_growth_power} provides a uniform $L^p$-bound, the convergence is true also in expectation.
    Now we can differentiate twice and therefore obtain \cref{eq:computation_curvature_hom}. 
    
    The polynomial growth of $P_t f$ and $\sigma^2 (P_t f)'' = P_t (\sigma^2 f'' )$ follows from the estimate \cref{eq:preli_bound_R_bis}, with $f$ and $\sigma^2 f$ instead of $f$.
    \end{proof}

    \begin{remark}
    Note that we recover \cref{thm:propagation_hom} when  $f$ is admissible. Indeed, in this case the r.h.s.\ of \cref{eq:computation_curvature_hom} is non-negative, so $(P_t f)'' \ge 0$, which in turn proves $P_t f$ is convex.
\end{remark}

We now apply \cref{thm:propagation_hom} to prove some propagation of strong convexity results. First recall that, given $\rho \in \RR$ and $g : \RR \to \RR$, $g$ is said to be $\rho$-semiconvex if $x \mapsto g(x) - \frac\rho2 x^2$ is convex.

\begin{corollary}\label{cor:strong_convexity}
        Let $\mu >0$, $\rho \in \RR$, and assume $f:\RR \to \RR$ is $\mu$-strongly convex with polynomial growth.
        \begin{enumerate}
            \item If $c(t) := \inf_{x\in \RR} \EE\left[\frac{\sigma^2(M_t^x)}{\sigma^2(x)}\right]$ is strictly positive, then $P_tf$ is $[\mu c(t)]$-strongly convex;
            \item If $\sigma^2$ is elliptic and bounded, then $P_tf$ is $\left[\mu\frac{\inf_{y \in \RR}\sigma^2(y)}{\sup_{y \in \RR} \sigma^2(y)}\right]$-strongly convex;
            \item If $\sigma^2$ is $\rho$-semiconvex, then $P_tf$ is $[\mu e^{\frac\rho 2 t}]$-strongly convex.
        \end{enumerate}
\end{corollary}

\begin{proof}
\begin{enumerate}
    \item Given $\lambda \in \RR$, we set $\Psi_\lambda :x \mapsto \lambda \frac{x^2}{2}$. By \cref{thm:propagation_hom}, as $f-\Psi_\mu$ is convex, $P_t(f- \Psi_\mu) = P_tf - P_t \Psi_\mu$ is also convex. Now, \cref{eq:computation_curvature_hom} applied to $\Psi_\mu \in \AAA$ yields $$(P_t \Psi_\mu )''(x) = \EE\left[\frac{\sigma^2(M_t^x)}{\sigma(x)^2} \Psi_\mu''(M_t^x)\right] = \EE\left[\frac{\sigma^2(M_t^x)}{\sigma^2(x)} \mu\right] \ge \mu c(t),$$ which proves $P_t\Psi_\mu$ is $\mu c(t)$-convex, i.e.\ $P_t\Psi_\mu-\Psi_{\mu c(t)}$ is convex. As the sum of two convex function is still convex, $f-\mu c(t) \frac{x^2}{2} =f - \Psi_{\mu c(t)} = (f - \Psi_\mu) + (\Psi_\mu - \Psi_{\mu c(t)})$ is convex.
    \item This follows directly from the first point and the trivial lower bound $c(t) \ge \mu\frac{\inf_{y \in \RR}\sigma^2(y)}{\sup_{y \in \RR} \sigma^2(y)}$.
    \item By the first point, it suffices to show that for all $t\ge 0$, we have $c(t)\ge e^{\frac \rho 2 t}$, which is equivalent to
    \begin{equation}\label{eq:consequence_martingale}
            \EE[\sigma^2(M_t^x)] \ge \sigma^2(x)e^{\frac \rho 2t}\quad\text{ for all $t\ge 0$ and $x\in\RR$.}
    \end{equation}
    As $\varphi: x \mapsto \sigma^2(x) - \frac \rho 2x^2$ is convex with quadratic growth, $(\varphi(M_t^x))_{t \ge 0}$ is a sub-martingale and has non-decreasing expectation. Thus, $$\EE[\sigma^2(M_t^x)-\frac\rho 2(M_t^x)^2] \ge \EE[\sigma^2(M_0^x)-\frac\rho 2(M_0^x)^2]= \sigma^2(x) - \frac  \rho 2 x^2,$$ which by the Itô isometry yields
    \begin{equation}
        \EE[\sigma^2(M_t^x)]  \ge \sigma^2(x) + \frac \rho 2 \EE[(M_t^x)^2-x^2] = \sigma^2(x) +\frac \rho 2 \int_0^t \EE[\sigma^2(M_s^x)]  ds,
    \end{equation}
    which in turn yields \cref{eq:consequence_martingale} by the Grönwall lemma with the function  $\theta(t) := \EE[\sigma^2(M_t^x)].$\qedhere
\end{enumerate}    
\end{proof}

    Hence, together with \eqref{SecondDerivativeODE} we get,
    \begin{align*}
        (R_\lambda^n \Psi)''(x)=(R_\lambda(R^{n-1}_\lambda \Psi))''(x)=\frac{2\lambda}{\sigma^2(x)}(R_\lambda^n \Psi(x)-R^{n-1}_\lambda \Psi(x)) = \frac{1}{\sigma^2(x)}\EE\left[ \Psi''(M_{\tau_1+...+\tau_n}^x)\sigma^2(M_{\tau_1+...+\tau_n}^x)\right]
    \end{align*}

    Since $R_\lambda^n \Psi$ is twice continuously differentiable, for any $x_0< x$ we can write it as,
    \begin{align}\label{eq:TaylorRepresentationResolvent}
        R_\frac{n}{t}^n\Psi(x) = R^n_\frac{n}{t}\Psi(x_0)+(R_\frac{n}{t}^n\Psi)'(x_0)(x-x_0) + \int_{x_0}^x (x-a)(R_\frac{n}{t}^n\Psi)''(a)\,da
    \end{align}
    By \cref{lem:pointwise_lim} under the standing assumptions $R_\frac{n}{t}^n\Psi(x)\to P_t\Psi(x)$ as well as $R^n_\frac{n}{t}\Psi(x_0) \to P_t \Psi(x_0)$. 
    We note since $\Psi$ is admissible by quadratic growth $\EE\left[ |\Psi''(M_{\tau_1+...+\tau_n}^x)\sigma^2(M_{\tau_1+...+\tau_n}^x)|\right]\le C(1+\EE[(M_{\tau_1+...+\tau_n}^x)^2])\le C(1+\EE[e^{C_2(\tau_1+...+\tau_n)}](1+x^2))$. By the same arguments as seen before $\EE[e^{C_2(\tau_1+...+\tau_n)}]$ is bounded uniformly in $n\ge1$. We deduce that there exists some constant $C_t$ such that for all $n$, 
    \begin{align*}
        |(R_\frac{n}{t}^n\Psi)''(x)|\le \frac{1}{\sigma^2(x)}C_t(1+x^2)
    \end{align*}
    Now because of continuity of $\Psi''\sigma^2$ and almost sure convergence of $\tau_1+...+\tau_2\to t$, we have 
    $$(R_{\frac{n}{t}}^n \Psi)''(x)= \frac{1}{\sigma^2(x)}\EE\left[ \Psi''(M_{\tau_1+...+\tau_n}^x)\sigma^2(M_{\tau_1+...+\tau_n}^x)\right]\to \frac{1}{\sigma^2(x)}\EE\left[ \Psi''(M_t^x)\sigma^2(M_t^x)\right]$$ by dominated convergence. Moreover for any $a\in[x_0,x]$, $$|(x-a)(R_\frac{n}{t}^n\Psi)''(a)|\le \frac{1}{\inf_{[x_0,x]}\sigma^2}(x-a)C_t(1+x^2)$$
    So again by dominated convergence we can deduce $$\int_{x_0}^x (x-a)(R_\frac{n}{t}^n\Psi)''(a)\,da\to \int_{x_0}^x (x-a)\frac{1}{\sigma^2(a)}\EE\left[ \Psi''(M_t^a)\sigma^2(M_t^a)\right]\,da$$. 
    Letting $n\to\infty$ in \eqref{eq:TaylorRepresentationResolvent} we obtain,
    $$P_t \Psi (x)=P_t \Psi (x_0) + \lim_{n\to\infty}(R_\frac{n}{t}^n\Psi)'(x_0)(x-x_0)+ \int_{x_0}^x (x-a)\frac{1}{\sigma^2(a)}\EE\left[ \Psi''(M_t^a)\sigma^2(M_t^a)\right]\,da$$.

\vspace{10cm}

\comm{STOP, below are the actual proofs.}
\begin{lemma}\label{lem:case_equal_one}
   The function $u_f$ is convex and has at most quadratic growth. Moreover, if $f$ is $\mu$-strongly convex and $\sigma^2$ is $\rho$-semiconvex, then $u_f$ is strongly convex with parameter $\mu \frac{\lambda}{\lambda-\frac{\rho}{2}} $.
\end{lemma}

\begin{proof}
    We start by proving the first statement. By \cref{eq:resolvant_ODE} and Jensen, for all $x \in \RR$, $$u_f''(x)=\frac{2\lambda}{\sigma^2(x)}(u_f(x)-f(x))) = \frac{2\lambda}{\sigma^2(x)}(\EE(f(M_\tau^x)-f(\EE(M_\tau^x))\geq 0,$$ which proves $u_f$ is convex. The growth condition then follows from \cref{lem:quadr_growth_u}. We now prove the second statement. The first step consists in showing that $ \theta: s \mapsto e^{-\frac \rho 2t}\EE[\sigma^2(M_t^x)]$ is non-decreasing; in the second step of the proof we will use $\theta(t) \ge \theta(0)$ for all $t \ge 0$, which rewrites
    \begin{equation}\label{eq:consequence_martingale}
        \EE[\sigma^2(M_t^x)] \ge \sigma^2(x)e^{\frac \rho 2t} \qquad \text{for all } t\ge 0.
    \end{equation}
    First, define $$\varphi : x \mapsto \sigma^2(x) - \frac \rho 2x^2, \qquad \Phi(t)=\mathbb E[\varphi(M^x_t)],\qquad K(t)=\int_0^t\mathbb E[\sigma^2(M^x_s)]\,ds .$$ By assumption $\varphi$ is convex with at most quadratic variation, which implies $(\varphi(M_t^x))_{t \ge 0}$ is a sub-martingale, which in turn proves $\Phi : t \mapsto \EE[\varphi(M_t^x)]$ is non-decreasing. By the Itô isometry, we have $\mathbb E[(M^x_t)^2]=x^2+K(t)$ and thus
    \begin{equation}\label{eq:ODE_basic}
        \mathbb E[\sigma^2(M^x_t)]=\Phi(t)+\frac{\rho}{2}\,\mathbb E[(M^x_t)^2]=\Phi(t)+\frac{\rho}{2}x^2+\frac{\rho}{2}K(t). 
    \end{equation}
    As $t \mapsto \EE[\sigma^2(M_t^x)]$ is continuous $K$ is $\mathcal C^1$ and satisfies inhomogeneous linear ODE 
    \begin{equation}
    \begin{cases}
    K'(t) = \frac \rho 2  K(t) + (\Phi(t) +\frac \rho 2 x^2) \\
    K(0) = 0
    \end{cases}.
    \end{equation}
    Solving this ODE yields 
    \begin{equation}\label{eq:formula_solution}
        e^{-\rho t/2}K(t)=\int_0^te^{-\rho s/2}\Big(\Phi(s)+\frac{\rho}{2}x^2\Big)\,ds .
    \end{equation}
    Multiplying \cref{eq:ODE_basic} by $e^{-\frac \rho 2 t}$ and inserting in \cref{eq:formula_solution} yields 
    \begin{align*}
        \theta (t) = e^{-\rho t/2}\,\mathbb E[\sigma^2(M^x_t)]&=e^{-\rho t/2}\Phi(t)+\frac{\rho}{2}\int_0^te^{-\rho s/2}\Phi(s)\,ds+\frac{\rho}{2}x^2\Big(e^{-\rho t/2}+\frac{\rho}{2}\int_0^te^{-\rho s/2}\,ds\Big)\\
        &= e^{-\rho t/2}\Phi(t)+\frac{\rho}{2}\int_0^te^{-\rho s/2}\Phi(s)\,ds+\frac{\rho}{2}x^2.
    \end{align*}
    By integration by parts (for Stieltjes integrals), for all $t_1 < t_2$,
    \begin{equation}
        \theta(t_2) - \theta(t_1) =e^{-\rho t_2/2}\Phi(t_2)-e^{-\rho t_1/2}\Phi(t_1)+\frac{\rho}{2}\int_{t_1}^{t_2}e^{-\rho s/2}\Phi(s)\,ds = \int_{t_1}^{t_2}e^{-\rho s/2}\,d\Phi(s).
    \end{equation}
    As $\Phi$ is increasing its associated Stietljes measure is non-negative, which ensures $\theta(t_2)\ge \theta(t_1)$.  Now, define $g : x \mapsto f(x) - \frac \mu 2 x^2$. By assumption, we know $g$ is convex. Therefore, by Jensen
    \begin{equation}\label{eq:base_strong_convexity}
        u_f(x)-f(x) = \EE[g(M_\tau^x)]-g(x) + \frac \mu 2\EE\left[{(M_\tau^x)}^2-x^2\right] \ge \frac \mu 2\EE[(M_\tau^x-x)^2].
    \end{equation}
    By independence of $\tau$ and Itô isometry, we have 
    \begin{equation*}
        \int_0^{+\infty} \lambda e^{-\lambda t} \EE[(M_t^x-x)^2] dt = \int_0^{+\infty} \lambda e^{-\lambda t} \int_0^t \EE[\sigma^2(M_s^x)] ds dt = \frac \mu 2 \int_0^{+\infty} \EE[\sigma^2(M_s^x)] e^{-\lambda s}ds.
    \end{equation*}
    By \cref{eq:consequence_martingale} and \cref{eq:base_strong_convexity}, we obtain
    \begin{equation}
        u_f(x)-f(x) \ge \frac{\mu}{2}\,\sigma^2(x)\int_0^{+\infty} \ e^{-(\lambda - \frac \rho 2) s}ds = \frac \mu 2 \frac {\sigma^2(x)} {\lambda - \frac \rho 2},
    \end{equation}
    which by \cref{eq:resolvant_ODE} yields $u_f''(x) \ge \mu \frac{ \lambda}{\lambda - \frac \rho 2} $ and concludes.
\end{proof}

\section{Time-inhomogeneous Case}\label{sec:inhomog_case} 

In this section, we consider a measurable diffusion coefficient $\sigma : [0,T] \times \RR \to \RR$ depending on space \emph{and} time. We assume that there exist two finite constants $S_\sigma,L_\sigma>0$ such that for all $x,y\in\RR$ and $t\in[0,T]$,
\begin{equation}\label{eq:assumption_coeff_inhomogeneous}
    0\le|\sigma(t,0)|\le S_\sigma \qquad \text{and} \qquad |\sigma(t,x)-\sigma(t,y)|\le L_\sigma|x-y|
\end{equation}
It is standard that these assumptions on $\sigma$  guarantee that the SDE, for any $s\in[0,T],x\in\RR$,
\begin{equation*}
    \begin{cases*}
    dM_t^{s,x} = \sigma(t,M_t^{s,x})\,dB_t,\quad t\in[s,T] \\
    M_s^{s,x} = x,
    \end{cases*}
\end{equation*}
has a unique strong solution $M^{s,x}$; see e.g.\ \cite[Theorem 3.17]{PR14}. Whenever we consider $s=0$, we drop the superscript and write $M^x$. Moreover, it is also standard that these assumptions on $\sigma$ guarantee that, for any $S_\sigma, L_\sigma$ satisfying  \eqref{eq:assumption_coeff_inhomogeneous}, there exists a constant $C_p$ depending only on $S_\sigma$ and $L_\sigma$ and $p$ such that: 
\begin{equation}\label{eq:lin_growth_power_inhom}
    \EE[|M^x_t|^p]\leq e^{C_pt}(1+|x|^p), \qquad  (t,x) \in [0,T] \times \RR,
\end{equation}
and   
\begin{equation}\label{eq:lipschitz_cont_power_inhom}
    \EE[|M^x_t-M_t^y|^p]\leq e^{C_p t}|x-y|^p, \qquad (t,x, y) \in [0,T]\times \RR \times \RR.
\end{equation}
For a proof of \cref{eq:lin_growth_power_inhom} and \cref{eq:lipschitz_cont_power_inhom}, we e.g.\ refer to \cite[Equation (3.16)(a)]{PR14} and \cite[Equation (3.18)]{PR14}, respectively. As before, to any map $f:\RR\to\RR$, we associate the map $$P_t f:x \mapsto  \EE[f(M_t^x)].$$ 

We start with the case where the coefficient $\sigma$ is piecewise constant in time.


\begin{lemma}\label{lem:piecewise}
    Let  $\sigma_1, \dots, \sigma_n$ be strictly positive Lipschitz continuous functions, $(0=t_0,\dots,t_n=T)$ be a partition of $[0,T]$, and define $$\sigma(t,x):=\sum_{k=1}^{n}\sigma_k(x)\mathds{1}_{\left( t_{k-1},t_{k}\right]}(t).$$  If $f$ is convex with polynomial growth, then $P_Tf$ is also convex.
\end{lemma}

\begin{proof}
    Let $B^{(k)}_t:=B_{t_{k-1}+t}-B_{t_{k-1}}$. We denote by $M^{(k),x}$ the unique strong solution to 
        \begin{equation*}
        \begin{cases*}
        dM^{(k),x}_t = \sigma_k(M^{(k),x}_t)dB^{(k)}_t\\
        M^{(k),x}_0 = x
        \end{cases*}
        \end{equation*}
    Then by pathwise uniqueness of the solutions, we have for all $k=1,...,n$ and $y\in\RR$ that $M_{t_k}^{t_{k-1,y}}=M^{(k),y}_{t_k-t_{k-1}}$. Let g be any function with polynomial growth, then 
    the Markov property yields
    \begin{equation} \label{eq:Markov_prop}  
        \EE\left[g(M_{t_k}^x)\middle| \FFF_{t_{k-1}} \right] = \left.\EE[g(M_{t_k}^{t_{k-1},y})]\right|_{y=M_{t_{k-1}}^x}=\left.\EE[g(M^{(k),y}_{t_k-t_{k-1}})]\right|_{y=M_{t_{k-1}}^x}
    \end{equation}
    Denoting $P^{(k)}_tg(x):=\EE[g(M_t^{(k),x})]$, we deduce for any function $g$ with polynomial growth,
    \begin{align} \label{eq:piecewise_hom_markov}
        P_{t_k}g(x) &= \EE\left[\EE\left[g(M_{t_k}^x)\middle| \FFF_{t_{k-1}} \right]  \right]
        =\EE[ P_{t_k-t_{k-1}}^{(k)}g(M_{t_{k-1}}^x)  ]= P_{t_{k-1}}P_{t_k-t_{k-1}}^{(k)}g(x).
    \end{align}
    Now we define $\Psi_k(x):=P_{t_k-t_{k-1}}^{(k)}...P_{t_n-t_{n-1}}^{(n)}f(x)$ and do a backward induction on $k$ to show
    \begin{align}\label{eq:piecewise_hom}
        P_Tf(x)=\Psi_1(x)=P_{t_1}^{(1)}P_{t_2-t_{1}}^{(2)}...P_{t_n-t_{n-1}}^{(n)}f(x)
    \end{align}
    and convexity.
    For $k=n$, we note that $\Psi_n(x):=P_{t_n-t_{n-1}}^{(n)}f(x)$ is convex with polynomial growth by \cref{thm:propagation_hom}. By \cref{eq:piecewise_hom_markov} we get,
    \begin{align*}
        P_Tf(x)=P_{t_{n-1}}P_{t_n-t_{n-1}}^{(n)}f(x)=P_{t_{n-1}}\Psi_n(x).
    \end{align*}
    Now let $k<n$ and assume $\Psi_{k+1}$ is convex with polynomial growth and that $P_Tf(x)=P_{t_k}\Psi_{k+1}(x)$. Then again applying \cref{thm:propagation_hom}, we deduce $\Psi_k(x)=P_{t_k-t_{k-1}}^{(k)}...P_{t_n-t_{n-1}}^{(n)}f(x)=P_{t_k-t_{k-1}}^{(k)}\Psi_{k+1}(x)$ is convex with polynomial growth. Now by the hypothesis and \cref{eq:piecewise_hom_markov} we get,
    \begin{align*}
        P_Tf(x)=P_{t_k}\Psi_{k+1}(x)=P_{t_{k-1}}P_{t_k-t_{k-1}}^{(k)}\Psi_{k+1}(x) = P_{t_{k-1}}\Psi_k(x).
    \end{align*}
    This finishes the induction argument and taking $k=1$ proves the claim.
\end{proof}

\begin{lemma}\label{lem:lipschitz_case_inhomogeneous}
    Let $f$ be convex with polynomial growth and $\sigma>0$. 
    Then $P_Tf$ is convex.
\end{lemma}

\begin{proof}
    We will approximate $M^x$ by processes that fit the framework of \cref{lem:piecewise}. To this end, define for all $n\in\NN$ and $k=1,...,n$,
    \begin{equation*}
        \sigma^{(n)}(t,x):= \left({\frac{n}{T}}\int_{\frac{k-1}{n}T}^{\frac{k}{n}T} \sigma(s,x)^2\,ds \right)^{\frac{1}{2}}\quad\text{for $t\in\left(\frac{k-1}{n}T,\frac{k}{n}T\right]$}.
    \end{equation*}
    For each $n\in\NN$ it is immediate that the coefficient $\sigma^{(n)}$ inherits the assumed properties of $\sigma$ with the same constants $S_\sigma$ and $L_\sigma$.
    Let $M^{(n)}$ be the unique strong solution to $dM^{(n)}_t=\sigma^{(n)}(t,M^{(n)}_t)\,dB_t$. For each $n\in\NN$, we are precisely in the situation of \cref{lem:piecewise} and therefore, $x\mapsto\EE\left[f\left(M^{(n),x}_T\right)\right]$ is convex.
    We will show that $M^{(n),x}_T\rightarrow M_T^x$ in $L^2$. 
    Once this is shown, we immediately have, $f(M^{(n),x}_T)\to f(M_T^x)$ in probability since $f$ is continuous. The family $(f(M^{(n),x}_T))_{n\ge1}$ is uniformly integrable, since 
    \begin{align*}
        \EE\left[  f(  M_T^{(n),x} )^2\right] \leq 2C_f^2(1+ \EE\left[  (  M_T^{(n),x} )^{2p}\right])\leq 2C_f^2(1+e^{C_{2p}T}(1+|x|^{2p})).
    \end{align*}
    Here we have used the fact that $\sigma^{(n)}$ satisfies \cref{eq:lin_growth_power_inhom} with $S_\sigma$ and $L_\sigma$, and that the constant $C_{2p}$ provided by \eqref{eq:lin_growth_power} depends only on $S_\sigma$ and $L_\sigma$. 
    Therefore the convergence is also true in $L^1$ and $P_Tf(x)=\EE[f(M^x_T)]=\lim_{n\to\infty}\EE[f(M^{(n),x}_T)]$.\\
    Hence we can write $P_Tf$ as the point-wise limit of functions that are convex, and conclude. 
    
    To prove convergence we start by showing that $\sigma^{(n)}$ approximates $\sigma$ in the right sense. Fix $R>0$. The precise convergence we need is,
    \begin{align} \label{SupConvergence}
        \int_0^T \sup_{|x|\leq R}|\sigma^{(n)}(s,x)-\sigma(s,x)|^2\,ds \to 0 \quad\text{as $n\to\infty$}.
    \end{align}
    For all $x\in\RR$, by the Lebesgue differentiation theorem $|\sigma^{(n)}(s,x)-\sigma(s,x)|\to 0$ for almost every $s\in[0,T]$. Then also on a set of full mass in $[0,T]$, the convergence also holds for finitely many space points simultaneously. More precisely, let $\MMM\subset\RR$ be any finite collection of points, then $\sup_{y\in\MMM}|\sigma^{(n)}(s,y)-\sigma(s,y)|\to 0$ as $n\to\infty$ for almost every $s\in[0,T]$.
    For all $m\in\NN$ consider the grid $\MMM_m:=\{\frac{z}{m}\}_{z=-\lfloor Rm\rfloor,...,\lfloor Rm \rfloor}\subset [-R,R]$. For any $x\in[-R,R]$ denote by $y_x$ its closest point in $\MMM_m$, it then holds,
    \begin{align*}
        |\sigma^{(n)}(s,x)-\sigma(s,x)|&\leq  |\sigma^{(n)}(s,x)-\sigma^{(n)}(s,y_x)|+|\sigma^{(n)}(s,y_x)-\sigma(s,y_x)|+|\sigma(s,y_x)-\sigma(s,x)|\\
        &\leq 2L_\sigma|x-y_x| + |\sigma^{(n)}(s,y_x)-\sigma(s,y_x)|\\
        &\leq \frac{2L_\sigma}{m} + \sup_{y\in\MMM_m}|\sigma^{(n)}(s,y)-\sigma(s,y)|.
    \end{align*}
    For every $m\in\NN$, there exists a set of full mass in $[0,T]$ such that $ \sup_{y\in\MMM_m}|\sigma^{(n)}(s,y)-\sigma(s,y)|\to0$ as explained above. We now restrict ourselves to the (countable) intersection of all such sets, which is still a set of full mass. On that set it holds that for all $m \ge 1$
    \begin{align*}
        0 \le \liminf_{n\to\infty} \sup_{x\in[-R,R]} |\sigma^{(n)}(s,x)-\sigma(s,x)| \le\limsup_{n\to\infty} \sup_{x\in[-R,R]} |\sigma^{(n)}(s,x)-\sigma(s,x)| \leq \frac{2L_\sigma}{m}.
    \end{align*}
   Letting $m$ go to $+\infty$, shows $\lim_{n\to\infty} \sup_{x\in[-R,R]} |\sigma^{(n)}(s,x)-\sigma(s,x)|=0$ for almost every $s\in[0,T]$.
   By dominated convergence this holds also in $L^2([0,T])$ since $\sup_{x\in[-R,R]} |\sigma^{(n)}(s,x)-\sigma(s,x)|^2\leq 8\max\{S^2_\sigma,L^2_\sigma\}(1+R^2)$, which proves \eqref{SupConvergence}.\\
   The main step is now an application of Grönwall's lemma with the function $\alpha(T):=\EE[|M_T^{(n)}-M_T|^2]$. By Itô's isometry, the inequality $(a+b)^2\leq 2a^2 + 2b^2$ and Lipschitz continuity, we get,
   \begin{align*}
       \alpha(T)&=\EE\left[|M_T^{(n)}-M_T|^2\right]=\EE\left[ \int_0^T \left| \sigma^{(n)}(s,M_s^{(n)})-\sigma(s,M_s)   \right|^2 \,ds        \right]\\
       &\leq 2\EE\left[ \int_0^T \left| \sigma^{(n)}(s,M_s^{(n)})-\sigma^ {(n)}(s,M_s)   \right|^2 \,ds        \right] +2\EE\left[ \int_0^T \left| \sigma^{(n)}(s,M_s)-\sigma(s,M_s)   \right|^2 \,ds        \right]\\
       &\leq 2L_\sigma^2 \EE\left[ \int_0^T \left| M_s^{(n)}-M_s   \right|^2 \,ds        \right] + 2\underbrace{\EE\left[ \int_0^T \left| \sigma^{(n)}(s,M_s)-\sigma(s,M_s)   \right|^2 \,ds        \right]}_{.=A^{(n)}(T)} \\
        &\leq 2L_\sigma^2 \int_0^T \alpha(s) \,ds      + 2A^{(n)}(T).
   \end{align*}
    Since $T\mapsto A^{(n)}(T)$ is increasing, Gronwall's lemma implies for all $n\in\NN$
    \begin{align} \label{Gronwall}
        0\leq\alpha(T)\leq 2 e^{2L_\sigma^2T} A^{(n)}(T). 
    \end{align}
    Let $\epsilon>0$. Then choose $R>0$ large enough, such that $\EE[\int_0^T  \mathds{1}_{|M_s|>R} | \sigma^{(n)}(s,M_s)-\sigma(s,M_s)  |^2 \,ds  ]\leq \epsilon/2$ for all $n\in\NN$. Indeed, this is possible as
    \begin{align*}
        \sup_{n\in\NN}\EE\left[\int_0^T  \mathds{1}_{|M_s|>R} | \sigma^{(n)}(s,M_s)-\sigma(s,M_s)  |^2 \,ds  \right]\leq \EE\left[\int_0^T  \mathds{1}_{|M_s|>R} 8\max\{S^2_\sigma,L^2_\sigma\}(1+M_s^2) \,ds  \right],
    \end{align*}
    and the r.h.s.\ goes to $0^+$ as $R$ goes to $+\infty$. Now for $n$ large enough $ \int_0^T \sup_{|x|\leq R}|\sigma^{(n)}(s,x)-\sigma(s,x)|^2\,ds<\epsilon/2$, by \eqref{SupConvergence}, and consequently,
    \begin{align*}
        &A^{(n)}(T) =\EE\left[ \int_0^T \left| \sigma^{(n)}(s,M_s)-\sigma(s,M_s)   \right|^2 \,ds        \right] \\
        &= \EE\left[ \int_0^T \mathds{1}_{|M_s|\leq R}\left| \sigma^{(n)}(s,M_s)-\sigma(s,M_s)   \right|^2 \,ds        \right] + \EE\left[ \int_0^T \mathds{1}_{|M_s|>R}\left| \sigma^{(n)}(s,M_s)-\sigma(s,M_s)   \right|^2 \,ds        \right] \\
        &\leq \int_0^T \sup_{|x|\leq R}|\sigma^{(n)}(s,x)-\sigma(s,x)|^2\,ds + \frac{\epsilon}{2}\\
        &\leq \epsilon.
    \end{align*}
    Summing up we have shown,
    \begin{align*}
        0\leq\EE\left[|M_T^{(n)}-M_T|^2\right]\leq 2 e^{2L_\sigma^2T} A^{(n)}(T) \to 0\quad\text{as $n\to\infty$.}
    \end{align*}
    which finishes the proof.
\end{proof}

\begin{remark}\label{rem:non_negative_sigma}
    The strict positivity assumption on $\sigma$ is not essential. Indeed we can extend the result of Lemma \ref{lem:lipschitz_case_inhomogeneous} to the case where $\sigma$ is non-negative by an approximation argument. Indeed, define $\sigma_\ee = (\sigma^2+\ee^2)^{1/2}$ and call the corresponding diffusion $M^\ee$. Since $\sigma_\ee$ inherits all assumed properties from $\sigma$ and additionally is strictly positive, the conclusions of the above lemma hold for all $M^\ee$. A Grönwall argument then shows $M^\ee_T\to M_T$ in $L^2$ as $\ee\to 0$ and a boundedness argument based on the polynomial growth of $f$ establishes pointwise convergence $P_Tf(x)=\lim_{\ee\to 0}\EE[f(M^{\ee,x}_T)]$ and thus convexity. 
\end{remark}

We finish the qualitative part of this section by removing the polynomial growth assumption on $f$.

\begin{theorem}\label{thm:final_propagation}
    Let $f:\RR \to \RR$ be convex. Then the function $P_Tf$ is convex.
\end{theorem}

\begin{proof}
    We recall that the Moreau envelope of a convex function $f:\RR\to\RR$ with parameter $\lambda\in\RR$ is defined by (see \cite[Definition 1.22]{RoWe09}), $$e_\lambda f(x)=\inf_{y\in\RR}\{f(y)+\frac{1}{2\lambda}|y-x|^2\}.$$ It satisfies $e_\lambda f(x)\uparrow f(x)$ as $\lambda\downarrow 0$ (\cite[Theorem~1.25]{RoWe09}).
    It is convex, differentiable and its derivative is $1/\lambda$-Lipschitz (\cite[Theorem 2.26 and Exercise 12.23]{RoWe09}). In particular, it has quadratic growth.
    By defining $f_n:=e_{1/n}f$ we have defined a sequence such that $f_n(x)\uparrow f(x)$ for all $x\in\RR$ and for all $n\in\NN$, $f_n$ satisfies the requirements of \cref{lem:lipschitz_case_inhomogeneous} and therefore $P_Tf_n(x)$ is convex. By monotone convergence, we have $P_Tf(x)=\lim_{n\to+\infty}P_Tf_n(x)$ and once more conclude, the pointwise limit is convex. 
\end{proof}

We now turn to the quantitative counterpart of the previous result. We start again with coefficients $\sigma$ that are piecewise constant in time.
\begin{lemma}\label{lem:piecewise_explicit}
    Let  $\sigma_1, \dots, \sigma_n$ be strictly positive Lipschitz continuous functions, $(0=t_0,\dots,t_n=T)$ be a partition of $[0,T]$, and define $$\sigma(t,x):=\sum_{k=1}^{n}\sigma_k(x)\mathds{1}_{\left( t_{k-1},t_{k}\right]}(t).$$ Assume $f \in \AAA_{\sigma_n}$ and for all $k \in \{1, \dots,n-1\}$, it holds
        \begin{equation} \label{assumption_bounded_ratios}
            \sup_{x \in \RR} \frac{\sigma_{k}^2(x)}{\sigma_{k+1}^2(x)} < +\infty.
        \end{equation}
        Then $P_T f$ is twice continuously differentiable and for all $x \in \RR$,
        \begin{equation}\label{eq:explicit_piecewise}
            (P_T f)''(x) = \EE\left[\frac{\sigma^2(t_1,M_{t_1}^x)}{\sigma^2(t_1,x)}\frac{\sigma^2(t_2,M_{t_2}^x)}{\sigma^2(t_2,M_{t_1}^x)}\cdots\frac{\sigma^2(T,M_{T}^x)}{\sigma^2(T,M_{t_{n-1}}^x)}f''(M_{T}^x)\right].
        \end{equation}
\end{lemma}

\begin{proof}
    We use the same notation and setup as in the proof of \cref{lem:piecewise}.\\
   We will show by backwards induction that for all $k=1,...,n$
    \begin{align} \label{induction_derivative}
        \Psi_k''(M_{t_{k-1}}^x)=\EE\left[\frac{\sigma_k^2(M_{t_k}^x)}{\sigma_k^2(M_{t_{k-1}}^x)}\cdots\frac{\sigma_n^2(M_{t_n}^x)}{\sigma_n^2(M_{t_{n-1}}^x)}f''(M_{t_n}^x)\middle| \FFF_{t_{k-1}}\right].
    \end{align}
    We start with $k=n$. According to \cref{lem:computation_curvature_hom}, which is applicable since $f$ is admissible for $\sigma_n$ by assumption,
    \begin{align*}
        \Psi_n''(x)=(P_{t_n-t_{n-1}}^{(n)}f)''(x)=\EE\left[ \frac{\sigma_n^2(M_{t_n-t_{n-1}}^{(n),x})}{\sigma_n^2(x)}f''(M_{t_n-t_{n-1}}^{(n),x})\right].
    \end{align*}
    Using the Markov property \eqref{eq:Markov_prop}, we immediately deduce
        \begin{align*}
        \Psi_n''(M_{t_{n-1}}^x)=\EE\left[ \frac{\sigma_n^2(M_{t_n}^{x})}{\sigma_n^2(M_{t_{n-1}}^x)}f''(M_{t_n}^{x})\middle| \FFF_{t_{n-1}}\right].
    \end{align*}
    We also deduce that $\Psi_n$ is admissible for $\sigma_{n-1}$. Indeed, by \cref{lem:computation_curvature_hom} we know $\Psi_n\in \AAA_{\sigma_n}$. This implies $\Psi_n$ is twice continuously differentiable and has polynomial growth. Moreover, we note that $\sigma_{n-1}^2\Psi_n''= \frac{\sigma_{n-1}^2}{\sigma_n^2}\sigma_n^2 \Psi_n''$, which has polynomial growth due to \eqref{assumption_bounded_ratios} and $\sigma_n^2\Psi_n''$ having polynomial growth.\\
    Now let $k<n$, and assume \eqref{induction_derivative} holds for $k+1$ and that $\Psi_{k+1}\in\AAA_{\sigma_k}$. Then again applying \cref{lem:computation_curvature_hom}, we have
    \begin{align*}
        \Psi_k''(x)=(P_{t_k-t_{k-1}}^{(k)}\Psi_{k+1})''(x)=
       \EE\left[ \frac{\sigma_k^2(M_{t_k-t_{k-1}}^{(k),x})}{\sigma_k^2(x)}\Psi_{k+1}''(M_{t_k-t_{k-1}}^{(k),x})\right].
    \end{align*}
    and $\Psi_k\in\AAA_{\sigma_k}$, which together with \eqref{assumption_bounded_ratios} again implies $\Psi_k\in \AAA_{\sigma_{k-1}}$.
    Next we use the Markov property, the formula for $\Psi_{k+1}''$ and the tower property to compute,
    \begin{align*}
         \Psi_k''(M_{t_{k-1}}^x)&=\EE\left[ \frac{\sigma_k^2(M_{t_k}^{x})}{\sigma_k^2(M_{t_{k-1}}^x)}\Psi_{k+1}''(M_{t_{k}}^x)\middle|  \FFF_{t_{k-1}}  \right]\\
         &= \EE\left[ \frac{\sigma_k^2(M_{t_k}^{x})}{\sigma_k^2(M_{t_{k-1}}^x)} \EE\left[\frac{\sigma_{k+1}^2(M_{t_{k+1}}^x)}{\sigma_{k+1}^2(M_{t_{k}}^x)}\cdots\frac{\sigma_n^2(M_{t_n}^x)}{\sigma_n^2(M_{t_{n-1}}^x)}f''(M_{t_n}^x)\middle| \FFF_{t_{k}}\right]  \middle|  \FFF_{t_{k-1}}  \right]\\
         &= \EE\left[ \frac{\sigma_k^2(M_{t_k}^{x})}{\sigma_k^2(M_{t_{k-1}}^x)} \frac{\sigma_{k+1}^2(M_{t_{k+1}}^x)}{\sigma_{k+1}^2(M_{t_{k}}^x)}\cdots\frac{\sigma_n^2(M_{t_n}^x)}{\sigma_n^2(M_{t_{n-1}}^x)}f''(M_{t_n}^x)\middle| \FFF_{t_{k-1}}\right].
    \end{align*}
     Taking $k=1$ proves the claim.
\end{proof}

In order to pass to the limit in \cref{eq:explicit_piecewise}, we need additional regularity assumptions on $\sigma.$

\begin{assumption}\label{assumption:BV}
    For all $y \in \RR$, assume $t\mapsto \log \sigma^2(t,y)$ is continuously differentiable on $[0,T]$, and there exist constants $M,K>0$ such that for all $x,y\in\RR$ and all $t\in[0,T]$,
    \begin{equation*}
         |\partial_t \log \sigma^2(t,y)| \le M, \qquad   |\partial_t \log \sigma^2(t,y)-\partial_t \log \sigma^2(t,x)|\le K|y-x|.
    \end{equation*}
\end{assumption}

\begin{theorem} \label{thm:formula}
    Assume $\sigma$ satisfies \cref{assumption:BV}, let $p>1$, and  $f$ be twice continuously differentiable with $p$-growth and there exists a constant $C>0$ such that for all $t\in[0,T]$ and $x,y\in\RR$,
    \begin{equation}\label{eq:assumption_BV_inhomogeneous}
       \sigma^2(t,x)|f''(x)| < C(1+|x|^p).
    \end{equation}
    Then, $P_Tf$ is twice continuously differentiable and
\begin{equation}\label{eq:formula_curavature}
        (P_T f)''(x) = \EE\left[ \frac{\sigma^2(T,M_T^x)}{\sigma^2(0,x)} f''(M_T^x) \exp\left(-\int_{0}^T \partial_t\log \sigma^2(t,M_t^x)  dt\right)\right],\qquad x \in \RR.
    \end{equation}
\end{theorem}

\begin{proof} We introduce the following notation for clarity, $\partial_1 \log \sigma^2(t,x):=\partial_t\log \sigma^2(t,x)$.

    \emph{Step 1:} The idea of the proof is to perform a piecewise approximation of $\sigma$ in order to apply \cref{lem:piecewise_explicit}, and then pass to the limit. Given $n\ge 1$, let $\pi^n = (t_0^n,\dots,t_n^n)$ be the uniform partition of $[0,T]$ and $\sigma^{(n)}$ be the diffusion coefficient defined by $$\sigma^{(n)}(t,x) = \sum_{k=1}^{n}\sigma\left(t_{k-1}^n,x\right)\mathds{1}_{\left( t_{k-1}^n,t_{k}^n\right]}(t).$$ We denote by $M^{(n),x}$ the only solution to $dM_t^{(n),x} = \sigma^{(n)}(t,M_t^{(n),x})\,dB_t$ with $M_0^{(n),x} = x$
    and  define $P_T^n f: x \mapsto \EE[f(M^{(n),x}_T)]$. By \cref{assumption:BV}, $$\sup_{y \in \mathbb{R}}\frac{\sigma^2(t_{k-1}^n,y)}{\sigma^2(t^n_{k},y)} = \sup_{y \in \RR} e^{\log \sigma^2(t_{k-1}^n,y)- \log \sigma^2(t_{k}^n,y)}\le e^{MT/n} \le e^{MT}.$$ As $(\sigma^{(n)})^2 f''$ has $p$-growth by \cref{eq:assumption_BV_inhomogeneous}, \cref{lem:piecewise_explicit} applies with $\sigma^{(n)}$ instead of $\sigma.$ Thus,
    \begin{align}\label{eq:approximating_equality}
        &(P_T^n f)''(x) \notag\\
        &= \EE\left[\frac{\sigma^2(T,M_T^{(n),x})}{\sigma^2(0,x)}f''(M_T^{(n),x})\exp\left(-\sum_{k=1}^n [\log \sigma^2(t_k,M_{t_k}^{(n),x}) - \log \sigma^2(t_{k-1},M_{t_{k}}^{(n),x})]\right)\right]. 
    \end{align}
    Define \begin{equation*}
        A_{T,n}(M^{(n),x}):=\sum_{k=1}^n [\log \sigma^2(t_k,M_{t_k}^{(n),x}) - \log \sigma^2(t_{k-1},M_{t_{k}}^{(n),x})],
    \end{equation*}
    and likewise $A_{T,n}(M^{x})$ with $M$ instead of $M^{(n)}$. The task is now to prove that $$Z_n^x := \frac{\sigma^2(T,M_T^{(n),x})}{\sigma^2(0,x)}f''(M_T^{(n),x})\exp\left(- A_{T,n}(M^x)\right),$$
    converges to $$Z^x:=\frac{\sigma^2(T,M_T^x)}{\sigma^2(0,x)} f''(M_T^x) \exp\left(-\int_{0}^T \partial_t\log \sigma^2(t,M_t^x)  dt\right)$$ in probability and that the family $(Z_n^x)_{n\ge1}$ is uniformly integrable. \\ 
    
    \emph{Step 2:} To prove the convergence in probability of $(Z_n^x)_{n \ge 1}$ to $Z^x$, we successively show the following convergences in probability:
    \begin{equation}\label{eq:list_convergences}
        \sigma^2(T, M_T^{(n),x})f''(M_T^{(n),x}) \to \sigma^2(T,M_T^x)f''(M_T^x), \qquad   A_{T,n}(M^x) \to \int_0^T\partial_1 \log \sigma^2(t,M_t^x)\,dt.
    \end{equation}
    First, as in the proof of \cref{lem:lipschitz_case_inhomogeneous}, one can show $M_T^{(n),x} \to M^{x}_T$ in $L^2$. Then the first convergence follows directly from the continuity of $\sigma^2(T,\cdot)$ and $f''$. To prove the second one, we successively show the following two convergences in probability:
    \begin{equation}\label{eq:convergence_A_two_parts}
        |A_{T,n}(M^x) - A_{T,n}(M^{(n),x})| \to 0, \qquad \left|\int_0^T\partial_1 \log \sigma^2(t,M_t^x)\,dt-A_{T,n}(M^x)\right| \to 0.
    \end{equation}
    For the first, by \cref{assumption:BV} and the Jensen inequality,
    \begin{align*}
        \left| A_{T,n}(M^x) - A_{T,n}(M^{(n),x}) \right| &= \left| \sum_{k=1}^{n} \left[\int_{t_{k-1}^n}^{t_k^n} \partial_1 \log \sigma^2\left(u,M_{t_k^n}^x\right) du - \int_{t_{k-1}^n}^{t_k^n} \partial_1 \log \sigma^2\left(u,M_{t_k^{n}}^{(n),x}\right) du\right] \right|\\
        &\le \sum_{k=1}^{n} K \left|M_{t_k^n}^x-M_{t_{k}^n}^{(n),x}\right|(t_k^n-t_{k-1}^n)\\
        &\le K T \sup_{t \in [0,T]} \left| M_t^x - M_t^{(n),x}\right|.
    \end{align*}
    Now, as $(M_t^x - M_t^{(n),x})_{t \in [0,T]}$ is a martingale, by Doob's inequality and since $M_T^{(n),x} \to M_T^x $ in $L^2$,
    \begin{equation}
        \EE\left[\left| A_{T,n}(M^x) - A_{T,n}(M^{(n),x})\right|^2\right] \le 4K^2 T^2\EE[|M_T^x-M_T^{(n),x}|^2]\to 0.
    \end{equation}
    Convergence in probability follows. For the second convergence of \cref{eq:convergence_A_two_parts}, note that
    \begin{align*}
    \left|\int_0^T\partial_1 \log \sigma^2(t,M_t^x)\,dt-A_{T,n}(M^x)\right|
    &=\left|\sum_{k=1}^{n}\int_{t^n_{k-1}}^{t^n_k}
     \partial_1\log \sigma^2\left(u,M^x_u\right)-\partial_1\log \sigma^2\left(u,M^x_{t^n_k}\right)\,du\right|\\
     &\le \sum_{k=1}^{n}\int_{t^n_{k-1}}^{t^n_k} K\left| M_u^x - M^x_{t^n_k}\right|\,du \\
     &\le KT \sup_{s,t\in[0,T]:|s-t|\le T/n}\left| M_s^x - M^x_t\right|,
     \end{align*}
    where the second line follows by Jensen's inequality and \cref{assumption:BV}. As $M^x$ has continuous paths, the right hand side goes to $0$ almost surely and thus in probability.      
    Finally, we proved \cref{eq:list_convergences} holds, which in turn proves  $Z_n^x \to Z^x$ in probability. \\
    
    \emph{Step 3:}
    We now establish that $(Z_n^x)_{n \ge 1}$ is uniformly integrable by showing it is bounded in $L^2$. As $\sigma^2(T,M_T^{(n),x}) |f''(M_T^{(n),x})| \le C ( 1 + |M_T^{(n),x}|^p)$ and, by \cref{assumption:BV}, 
    \begin{align*}
        A_{T,n}(M^{(n),x}) &\le \sum_{k=1}^{n} |\log \sigma^2(t_k^n,M_{t_k^n}^{(n),x}) - \log \sigma^2(t^n_{k-1},M_{t^n_{k}}^{(n),x})| \\
        &\le \sum_{k=1}^{n} \int_{t^n_{k-1}}^{t^n_k} \left| \partial_1  \log \sigma^2(u,M_{t_k^n}^{(n),x}) \right| \,du               \\
        &\le  n\frac{T}{n}M= MT,
    \end{align*}
    we get
    \begin{equation}
        |Z_n^x| = \left| \frac{\sigma^2(T,M_T^{(n),x})}{\sigma^2(0,x)}f''(M_T^{(n),x})\exp\left(- A_{T,n}(M^x)\right) \right| \le \frac{C \left(1+|M_T^{(n),x}|^p\right)}{\sigma^2(0,x)}e^{MT}.
    \end{equation}
    We can now employ \cref{eq:lin_growth_power_inhom} to get a bound on the second moment of $Z_n^x$ uniformly in $n$. Indeed as for all $n\ge1$, the coefficients $\sigma^{(n)}$ satisfy \eqref{eq:lin_growth_power_inhom} and \eqref{eq:lipschitz_cont_power_inhom} with the same constant $S_\sigma, L_\sigma$, we get,
     \begin{equation}\label{eq:the_UI_bound}
         \EE[|Z_n^x|^2]  \le \left(\frac{Ce^{MT}}{\sigma^2(0,x)}\right)^2 2 \left(1+\EE[|M_T^{(n),x}|^{2p}]\right) \le \left(\frac{Ce^{MT}}{\sigma^2(0,x)}\right)^2 2 \left(1+e^{C_{2p}T}(1+|x|^{2p})\right).
     \end{equation}
     This proves uniform integrability, which together with the convergence of Step 2 proves $\EE[Z_n^x] \to \EE[Z^x].$ \\

    \emph{Step 4:} By \cref{lem:computation_curvature_hom}, $P_T^n f$ is twice continuously differentiable and the Taylor formula with integral remainder yields, for all $n\ge 1$ and $x\in \RR$,
    \begin{equation}\label{eq:taylor_int_inhomogeneous}
        (P_T^n f)(x) = (P_T^n f)(0) + (P_T^n f)'(0)x + \int_0^x (x-y) (P_T^n f)''(y) \,dy.
    \end{equation}
    Since $ (P_T^n f)''(y) = \EE[Z_n^y] \to \EE[Z^y]$ and $\sup_{y \in [0,x], n\ge 1} |\EE[Z_n^y]|$ is finite by \cref{eq:the_UI_bound}, the dominated convergence theorem yields $$\int_0^x (x-y) (P_t^n f)''(y) \,dy \to \int_0^x (x-y) \EE[Z^y] dy.$$
    As $P_t^n f(y) \to P_t f(y)$, we get $(P_t^n f)'(0) \to  (P_t f)(1) - (P_t f)(0) - \int_0^1 (1-y) \EE[Z^y] dy =:b$. Passing to the limit in $n$ in \cref{eq:taylor_int_inhomogeneous}, we get 
    \begin{equation}
        (P_t f)(x) = (P_t f)(0) + bx + \int_0^x (x-y) \EE[Z^y] dy.
    \end{equation}
    If $y \to \EE[Z^y]$ was continuous, differentiating twice yields  $(P_tf)''(x) = \EE[Z^x]$, which is exactly \cref{eq:formula_curavature}. It is therefore left to show continuity of $y \to \EE[Z^y]$.\\
     
    \emph{Step 5:} We take a sequence $(x_n)_{n\ge1}$ with $x_n\to x$ in $\RR$.
    Arguing as in the proof of \cref{lem:computation_curvature_hom} with \eqref{eq:lipschitz_cont_power_inhom} we deduce that 
    we have the following convergence in probability:
    \begin{equation}\label{eq:the_obvious}
        \sigma^2(T,M_T^{x_n}) f''(M_T^{x_n}) \to \sigma^2(T,M_T^{x}) f''(M_T^x).
    \end{equation}
    Moreover, by  \cref{assumption:BV} and the Jensen inequality,
    \begin{align*}
    &\left|\int_0^T\partial_1 \log \sigma^2(t,M_t^{x_n})\,dt-\int_0^T\partial_1 \log \sigma^2(t,M_t^x)\,dt\right| \\
    &\le\ \int_0^T\left|\partial_1 \log \sigma^2(t,M_t^{x_n})-\partial_1 \log \sigma^2(t,M_t^x)\right|\,dt\
    \le\ KT\sup_{t\le T}|M^{x_n}_t-M^{x}_t|.
    \end{align*}
    By Doob's maximal inequality and again \eqref{eq:lipschitz_cont_power_inhom} the right hands side converges to $0$ in $L^2$, thus in probability.
    Together with \cref{eq:the_obvious} and continuity of $\sigma(0,\cdot)$, this proves $Z^{x_n} \to Z^x$ in probability. We are left to show that $(Z^{x_n})_n$ is uniformly integrable, which we do by showing it is bounded in $L^2$. Note $R := \sup_n |x_n| < \infty$. Since $\sigma^2(0,\cdot)$ is strictly positive and continuous, $\delta := \inf_{|y| \le R} \sigma^2(0,y)$ is strictly positive. By \cref{eq:assumption_BV_inhomogeneous} and \cref{assumption:BV}, we have 
    \begin{equation}
        \left|Z^{x_n}\right| \le \frac{C\left(1+\left|M^{x_n}_T\right|^{p}\right)}{\delta} \exp\left(-\int_{0}^T \partial_1\log \sigma^2(t,M_t^{x_n})  dt\right)   \ \le\ \frac{C\left(1+\left|M^{x_n}_T\right|^{p}\right)}{\delta}e^{MT}.
    \end{equation}
    By \cref{eq:lin_growth_power_inhom}, we get
    $$
    \sup_{n\ge1}\mathbb{E}\left[|Z^{x_n}|^{2}\right]     \ \le\ \left(\frac{C\,e^{MT}}{\delta}\right)^{2}       2\left(1+e^{C_{2p}T}\left(1+R^{2p}\right)\right)\ <\ +\infty,
    $$
    which proves uniform integrability. Thus $\EE[Z^{x_n}] \to \EE[Z^x]$, so $x \mapsto \EE[Z^x]$ is continuous. 
\end{proof}

\begin{remark}
    We can obtain the same formula at least formally starting with the Kolmogorov backwards equation. We assume enough regularity on $f$ and $\sigma$ that all upcoming expressions exist. Then $u(t,x):=\EE[f(M_T^{t,x})]$ satisfies the Kolmogorov backwards equation (\cite[Chapter 5, Theorem 6.1]{Fr10}),
    \begin{align*}
        \begin{cases*}
            \partial_t u+ \frac{1}{2}\sigma^2\partial_{xx}u=0\\
           u(T,x)=f(x)
        \end{cases*}
    \end{align*} 
    By taking twice the derivative with respect to space in the PDE, the function $v(t,x):=\sigma^2\partial_{xx}u(t,x)$ satisfies
    \begin{align*}
        \begin{cases*}
            \partial_t \frac{v}{\sigma^2}+ \frac{1}{2}\partial_{xx}v=0\\
           v(T,x)=\sigma^2(T,x)f''(x)
        \end{cases*}
    \end{align*} 
    Expanding $ \partial_t \frac{v}{\sigma^2}$ and multiplying both sides of the equation by $\sigma^2$ we get
     \begin{align*}
        \begin{cases*}
            \partial_t v+ \frac{1}{2}\sigma^2 \partial_{xx}v - \frac{\partial_t \sigma^2}{\sigma^2}v=0\\
           v(T,x)=\sigma^2(T,x)f''(x).
        \end{cases*}
    \end{align*}
    According to the Feynman-Kac formula (\cite[Chapter 6, Theorem 5.3]{Fr10}, the solution $v=\sigma^2\partial_{xx}u(t,x)$ of that PDE has a stochastic representation given precisely by
    \begin{align*}
        v(t,x)=\sigma^2(t,x)\partial_{xx}u(t,x)=\EE\left[ \sigma^2(T,M_T^{t,x}) f''(M_T^{t,x}) \exp\left(-\int_{t}^T \partial_t\log \sigma^2(u,M_u^{t,x}) \, du\right)\right].
    \end{align*}
\end{remark}

We now prove propagation of strong convexity. We could follow the same strategy as in the time-homogeneous case, relying on the explicit formula for $(P_Tf)''$ above. Alternatively, one may copy the strategy used for the qualitative results and stepwise relax the required assumptions. We adopt the latter approach, as it allows for a broader class of diffusion coefficients directly.

\begin{proposition}\label{prop:propagate_inhomo_strong}
    Let $\mu>0$, $\rho:[0,T]\to\RR$ be integrable and assume $f:\RR \to \RR$ is $\mu$-strongly convex, while $\sigma^2(t,\cdot)$ is $\rho(t)$-semiconvex for all $t\leq T$. Then $P_Tf$ is $\mu e^{\frac{1}{2}\int_0^T \rho(t)\,dt}$-strongly convex.
\end{proposition}

\begin{proof}
    \emph{Step 1:}
    We first put ourselves in the situation of \cref{lem:piecewise} and use the same notation as in the proof. We therefore have to additionally assume that $f$ has polynomial growth, $\sigma$ is piecewise constant in time, with $\sigma_k^2$ being $\rho_k$-semiconvex and strictly positive. Now we imitate the backwards induction argument to show that $P_Tf=\Psi_1$ is $\mu e^{\frac{1}{2}\sum_{i=1}^n (t_i-t_{i-1})\rho_i}$-strongly convex.
    We initialize by noting that $\Psi_n=P_{t_n-t_{n-1}}^{(n)}f$ is $\mu e^{\frac{1}{2}(t_n-t_{n-1})\rho_n}$-strongly convex as a consequence of \cref{cor:strong_convexity}. Then assuming $\Psi_{k+1}$ is $\mu e^{\frac{1}{2}\sum_{i=k+1}^n (t_i-t_{i-1})\rho_i}$-strongly convex, we argue $\Psi_{k}=P_{t_k-t_{k-1}}^{(k)}\Psi_{k+1}$ is $\mu e^{\frac{1}{2}\sum_{i=k+1}^n (t_i-t_{i-1})\rho_i}e^{\frac{1}{2}(t_{k}-t_{k-1})\rho_{k}}=\mu e^{\frac{1}{2}\sum_{i=k}^n (t_i-t_{i-1})\rho_i}$-strongly convex, again by \cref{cor:strong_convexity}. Taking $k=1$, we have shown, $P_Tf$ is $\mu e^{\frac{1}{2}\sum_{i=1}^n (t_i-t_{i-1})\rho_i}$-strongly convex.\\
    \emph{Step 2:} Next we only assume for $f$ to have polynomial growth and $\sigma>0$. We follow the same approximation strategy as in \cref{lem:lipschitz_case_inhomogeneous} and use the notation from the proof. 
    We note that $\sigma_k^2$ is $\rho_k:=n\int_{(k-1)/n}^{k/n}\rho(t)\,dt$-semiconvex. By Step 1, $x\mapsto\EE[f(M_T^{(n),x})]$ is $\mu e^{\frac{1}{2}\sum_{i=1}^n \frac{1}{n}\rho_i}=\mu e^{\frac{1}{2}\int_0^T \rho(t)\,dt}$-strongly convex for all $n\in\NN$. Letting $n\to\infty$, the same is true for the limiting function $P_Tf$.\\
    \emph{Step 3:} Next we follow the approximating strategy of \cref{rem:non_negative_sigma} to allow for $\sigma\ge0$. To do so note that if $\sigma^2(t,\cdot)$ is $\rho(t)$-semiconvex for all $t$, then so is the translation $\sigma_\epsilon^2$ and letting $\epsilon\to 0$, the result follows.\\
    \emph{Step 4:} The last step is to remove the polynomial growth assumption on $f$, just as in \cref{thm:final_propagation}. We again use the Moreau envelope $e_\lambda f$ to approximate $f$. If $f$ is $\mu$-strongly convex, then $e_\lambda f$ is strongly convex with parameter $\frac{\mu}{1+\lambda \mu}$ (see \cite[Section 5, Lemma 8]{ReLePa25}) and has quadratic growth. So by Step 3, $P_Tf_n$ is $\frac{\mu}{1+ \frac{1}{n}\mu}e^{\frac{1}{2}\int_0^T \rho(t)\,dt}$-strongly convex. Then the limit $P_Tf$ is strongly convex with parameter $\lim_{n\to\infty}\frac{\mu}{1+\frac{1}{n}\mu}e^{\frac{1}{2}\int_0^T \rho(t)\,dt}=\mu e^{\frac{1}{2}\int_0^T \rho(t)\,dt}$. 
\end{proof}

\begin{remark}
    The connection between the strong convexity parameter of $P_Tf$ and the semiconvexity parameter of $\sigma^2$ is particularly transparent in the case where $\sigma^2$ is regular. Assume $\sigma^2$ has one continuous derivative in time and is twice continuously differentiable in space, where all derivatives are bounded, and $f$ is twice continuously differentiable such that $f''$ has polynomial growth. 
    In that case we can apply \cref{thm:formula} and  obtain via a change of measure, explained below,
    \begin{align} \label{eq:second_second_deriv}
        (P_Tf)''(x) = \EE\left[ f''(X_T^x)e^{\int_0^T  \frac{1}{2}\partial_{xx}\sigma^2(s,X_s^x)    \,ds}  \right],
    \end{align}
    where $X^x$ is the solution to $dX_t^x=\sigma(t,X_t^x)\,dB_t+\partial_x \sigma^2(t,X_t^x) \,dt$.
    Now, if $f$ is $\mu$-strongly convex and $\sigma^2(t,\cdot)$ is $\rho(t)$-semiconvex  we can immediately deduce
    \begin{align*}
        (P_Tf)''(x)&\ge  \mu e^{\int_0^T\frac{1}{2}\rho(s)\,ds}.
    \end{align*}
    To prove \eqref{eq:second_second_deriv} we apply Itô's formula to the process $t\mapsto \log\left(\sigma^2(t, M_t^x)/\sigma^2(0,x)\right)$ and compute
    \begin{align*} 
        &\log\frac{\sigma^2(t,M_t^x)}{\sigma^2(0,x)}\\
        &= \int_0^t 2 \partial_x\sigma(s,M_s^x)\,dB_s + \int_0^t  \partial_{xx}\sigma(s,M_s^x)\sigma(s,M_s^x)-(\partial_x \sigma(s,M_s^x))^2 + \partial_t \log(\sigma^2(s,M_s^x))   \,ds .
    \end{align*}
    Noting that $\partial_{xx}\sigma\sigma-(\partial_x \sigma)^2=\frac{1}{2}\partial_{xx}(\sigma^2)-2(\partial_x \sigma)^2$, and denoting the exponential martingale $\EEE_t:=\exp(\int_0^t 2  \partial_x \sigma(s,M_s^x)\,dB_s-\int_0^t 2  (\partial_x \sigma(s,M_s^x))^2 \,ds  )$, we can compute
    \begin{align*}
         \frac{\sigma^2(t,M_t^x)}{\sigma^2(0,x)}=\EEE_t\exp{\left(\int_0^t  \frac{1}{2}\partial_{xx}\sigma^2(s,M_s^x) + \partial_t \log(\sigma^2(s,M_s^x))   \,ds\right)}.
    \end{align*}
    Since the derivatives of $\sigma$ are bounded by assumption, the process $\EEE$ is a true martingale and defines a probability measure $\QQ$ on $(\Omega,\FFF_T)$ by $d\QQ:=\EEE_T\,d\PP$. We invoke now Girsanov's theorem and \cref{thm:formula} to compute explicitly the second derivative of $P_Tf$ as
    \begin{align*}
        (P_Tf)''(x)&= \EE\left[ \frac{\sigma^2(T,M_T^x)}{\sigma^2(0,x)} f''(M_T^x) \exp\left(-\int_{0}^T \partial_t\log \sigma^2(t,M_t^x)  dt\right)\right]\\
        &=  \EE\left[\exp{\left(\int_0^T  \frac{1}{2}\partial_{xx}\sigma^2(s,M_s^x)    \,ds\right)}  f''(M_T^x)\EEE_t\right]\\
        &= \EE_{\QQ}\left[\exp{\left(\int_0^T  \frac{1}{2}\partial_{xx}\sigma^2(s,M_s^x)    \,ds\right)}  f''(M_T^x)\right],
    \end{align*}
    where now $M$ is the solution to $dM_t^x=\sigma(t,M_t^x)\,dW_t+\partial_x \sigma^2(t,M_t^x) \,dt$ with $M_0=x$ for a $\QQ$-Brownian motion $W=(W_t)$. By uniqueness in law we have shown \eqref{eq:second_second_deriv}.
\end{remark}

\section{Comparison of volatilities and convex order at a terminal time}\label{sec:comparison_vols}

We finish the paper by remarking how the techniques here employed can be used to recover another well-known result from the literature, concerning the comparison (in convex order) for one-dimensional martingales whose volatility coefficients are pointwise ordered. See \cite[Theorem 3]{Ha85} for the original result, and \cite[Theorem 6.2]{ElJeSh98}, \cite[Theorem 2.1]{Ho98c}, or \cite[Theorem 7]{JaTy03}  for more recent references. For ease of exposition, we content ourselves with the following version of said result: If $\sigma^2(t,x)\leq \bar{\sigma}^2(t,x)$ for all $(t,x)$, and these coefficients satisfy the usual hypotheses of the Itô theorem on existence and uniqueness of strong solutions, then\footnote{For $X,Y$ integrable, they are is convex order $X\leq_cY$ iff $\mathbb E[f(X)]\leq \mathbb E[f(Y)] $ for all $f$ convex of linear growth.}
$$M_0\leq_c \bar M_0\Longrightarrow M_T\leq_c\bar M_T,$$
where $M$ solves the SDE driven by $\sigma$, and $\bar M$ the SDE driven by $\bar\sigma$. To illustrate how our methodology recovers this result, we only sketch the main steps below. We remark that propagation of convexity, studied in the rest of the paper, plays a role in these arguments too.\\

Step 1: Suppose $M_0=\bar M_0=x_0$ and both $\sigma^2,\bar\sigma^2$ are time-homogeneous. Then one-dimensional diffusion theory shows that
$M_t=B_{A_t}$ and $\bar M_t=B_{\bar A_t}$, with $B$ a Brownian motion started at $x_0$, and where $A$ (resp.$\bar A$) is the right-continuous inverse of $\Gamma_t:= \int L^x_t/\sigma^2(x)dx$ (resp.\ of $\bar\Gamma_t:= \int L^x_t/\bar\sigma^2(x)dx$), with $L$ being the field of local times of $B$. Ergo $A_t\leq \bar A_t$ for each $t$ and we directly conclude.\\

Step 2: As in Step 1, but now $M_0\sim\mu\leq_c \bar\mu\sim\bar M_0$. By propagation of convexity, if $f$ is convex with linear growth, then $x\mapsto \mathbb{E}[f(\bar M_T^x)]$ is convex. It follows that
\begin{align*}
    \mathbb E[f(\bar M_T)]=& \int \mathbb{E}[f(\bar M_T^x)]\bar\mu(dx) \\ \geq & \int \mathbb{E}[f(\bar M_T^x)]\mu(dx) \\  \geq &\int \mathbb{E}[f( M_T^x)]\mu(dx) \\ =& \mathbb E[f( M_T)],    
\end{align*}
where in the last inequality Step 1 is invoked. We conclude again that $M_T\leq_c\bar M_T$.\\

Step 3: Suppose now that $\sigma^2,\bar \sigma^2$ are piecewise time-homogeneous on a common time-grid $0=t_0<t_1<\dots <t_N:=T$, and that we have succeeded in proving $M_{t_k}\leq_c\bar M_{t_k}$. Then by Step 2 we also have $M_{t_{k+1}}\leq_c\bar M_{t_{k+1}}$. Hence, starting from $M_0\leq_c \bar M_0$, induction shows $M_T\leq_c\bar M_T$.\\

Final Step: Fix $N\in\mathbb N$. On the time grid with $\{t_k:=Tk/N\}_{k=0}^N$ we define the approximations $\sigma^2_N(t,x):=\frac{N}{T}\int_{t_{k}}^{t_{k+1}}\sigma^2(s,x)dx$ 
and $\bar\sigma^2_N(t,x):=\frac{N}{T}\int_{t_{k}}^{t_{k+1}}\bar\sigma^2(s,x)dx$, whenever $t\in[t_k,t_{k+1})$. These are piecewise time-homogeneous on a common time grid, and they are ordered the same as $\sigma^2$ and $\bar \sigma^2$ are, so Step 3 gives us comparison in convex order. Passing to $N\to \infty$ we conclude.
\appendix

\section{Proof of the resolvent equation}

This section provides an elementary self contained proof of \cref{lem:resolvant}. First, observe that, if $u$ is a solution of our ODE, then the Itô formula ensures that the process 
\begin{equation}\label{eq:martingale_by_Itô}
    X_t^x:= u(M_t^x)-\int_0^t \lambda(u(M_s^x)-f(M_s^x))\,ds, \qquad t \ge 0
\end{equation}
defines a martingale. Here the argument goes the other way: starting with $u$ defined by $u(x): = \EE[f(M_\tau^x)]$, we show that the process $X^x$ defined by \cref{eq:martingale_by_Itô} is a martingale, which in turn will yield that $u$ solves our ODE.

\begin{lemma} \label{lem:UI_martingale}
    Given $x\in\RR$, let $X^x=(X^x_t)_{t\geq0}$ be defined by \cref{eq:martingale_by_Itô}.
    \begin{enumerate}
        \item  Then $X^x=(X^x_t)_{t\geq0}$ is a martingale.
        \item  Let $a,b \in \RR$ be such that $a<x<b$, and define $T_{a,b}:=\inf\{t>0:M_t^x\notin(a,b)\}$. Then, the stopped process $\left(X^x_{t\wedge T_{a,b}}\right)_{t>0}$ is uniformly integrable
    \end{enumerate}  
\end{lemma}

\begin{proof}
As $u$ and $f$ have polynomial growth, integrability is immediate. To prove the martingale property, observe that the Markov property of $M$ yields, for all $h>0$,
    \begin{align} \label{Markov}
        u(M_{s+h}^x)=\int_0^{+\infty}\lambda e^{-\lambda t}\left.\EE[f(M_t^y)]\right|_{y=M_{s+h}^x} \,dt = \int_0^{+\infty}\lambda e^{-\lambda t}\EE\left[f(M_{s+h+t}^x)\middle| \mathcal{F}_{s+h}\right] \,dt.
    \end{align}
    Using the tower property, this yields
    \begin{align*}
        g(h):= \EE\left[u(M_{s+h}^x)\middle| \mathcal{F}_{s}\right] &= \EE\left[ \int_0^{+\infty}\lambda e^{-\lambda t}\EE\left[f(M_{s+h+t}^x)\middle| \mathcal{F}_{s+h}\right] \,dt   \middle| \mathcal{F}_{s}\right]\\
        &= \int_0^{+\infty}\lambda e^{-\lambda t}\EE\left[f(M_{s+h+t}^x)\middle| \mathcal{F}_{s}\right] \,dt  \\
        &= e^{\lambda h}\int_h^{+\infty}\lambda e^{-\lambda t}\EE\left[f(M_{s+t}^x)\middle| \mathcal{F}_{s}\right] \,dt.
    \end{align*}
    As $f$ is continuous with $p$ growth, the expression under the integral above is continuous in $t$. Therefore $g$ is continuously differentiable and $g'(h)=\lambda g(h)-\lambda \EE\left[f(M_{s+h}^x)\middle| \mathcal{F}_{s}\right]$. Hence
    \begin{align*}
       \EE\left[  u(M_t^x) - u(M_s^x)       \middle| \mathcal{F}_{s}\right] = g(t-s)-g(0) =\int_0^{t-s} \lambda ( \EE\left[u(M_{s+h}^x)\middle| \mathcal{F}_{s}\right] - \EE\left[f(M_{s+h}^x)\middle| \mathcal{F}_{s}\right]) \, dh,
    \end{align*}
    so that
    \begin{align*}
        &\EE\left[ X_t-X_s\middle| \mathcal{F}_{s}\right] \\
        &= \EE\left[  u(M_t^x) - u(M_s^x)       \middle| \mathcal{F}_{s}\right] + \EE\left[  \int_s^t \lambda(f(M_h^x)-u(M_h^x))\,dh      \middle| \mathcal{F}_{s}\right] \\
        &= \int_0^{t-s} \lambda ( \EE\left[u(M_{s+h}^x)\middle| \mathcal{F}_{s}\right] - \EE\left[f(M_{s+h}^x)\middle| \mathcal{F}_{s}\right] )\, dh+ \EE\left[  \int_s^t \lambda(f(M_h^x)-u(M_h^x))\,dh      \middle| \mathcal{F}_{s}\right]\\
        &=0,
    \end{align*}
    which concludes the proof of the first point. 
    
    To prove the second point, we show that our stopped process is dominated by an integrable random variable. Since $a\leq M_{t\wedge T_{a,b}} \leq b$, 
    \begin{align*}
        \left|X_{t\wedge T_{a,b}}\right| &\leq \left| u(M_{t\wedge T_{a,b}}^x)\right|+\lambda\int_0^{t\wedge T_{a,b}} \left|f(M_s^x)\right|+\left|u(M_s^x)\right|\,ds\\
        &\leq \sup_{[a,b]} |u| + \lambda \left(\sup_{[a,b]} |f|+ \sup_{[a,b]} |u|\right)T_{a,b}.
    \end{align*}
    Since $\sigma$ is strictly positive and continuous, $\inf_{[a,b]} \sigma^2$ is strictly positive. As $$ \left(\inf_{[a,b]} \sigma^2\right)\EE[T_{a,b}] \le \EE\left[ \int_0^{T_{a,b}}\sigma(M_s^x)^2\,ds \right] = \EE\left[ M_{T_{a,b}}^2-x^2\right] < +\infty,$$ this concludes the proof of the second point.
\end{proof}

\begin{proof}[\textbf{Proof of \cref{lem:resolvant}}]
    Let $X^x$ be as in \cref{eq:martingale_by_Itô} and $T_{a,b}$ be as in  \cref{lem:UI_martingale}. By \cref{lem:UI_martingale}, $X_{T_{a,b}\wedge \cdot}$ is a uniformly integrable martingale, and the optional stopping theorem yields
    \begin{align}\label{eq:ResolventMartingale}
        u(x)=\EE[X_0]=\EE[X_{T_{a,b}}] =  \EE\left[ u(M_{T_{a,b}}^x)\right] + \EE\left[\int_0^{T_{a,b}} \lambda(f(M_s^x)-u(M_s^x))\,ds \right].
    \end{align}
    We compute both terms on the right hand side separately. As $\EE[M_{T_{a,b}}^x]=x$ and $M_{T_{a,b}}^x \in \{a,b\}$, $$\PP(M_{T_{a,b}}=b)= \frac{x-a}{b-a} \qquad \text{and} \qquad \PP(M_{T_{a,b}}=a)=\frac{b-x}{b-a},$$ which yields $\EE\left[ u(M_{T_{a,b}}^x)\right] = u(a)\frac{b-x}{b-a} + u(b) \frac{x-a}{b-a}.$
    For the second term, define $g$ and $w$ by
    \[
    g(y):=\lambda\frac{f(y)-u(y)}{\sigma(y)^2}, \qquad
    w(z):=-2\int_a^z(z-y)\,g(y)\,dy.
    \]
    Since $g$ is continuous by \cref{lem:quadr_growth_u}, $w$ is twice continuously differentiable and $w'(z)=-2\int_a^zg(y)\,dy$ and $w''(z)=-2g(z)$ for all $z \in \RR$. By Itô formula, 
    \[
    w(M_{t\wedge T_{a,b}})=w(x)+\int_0^{t\wedge T_{a,b}}w'(M_s)\,\sigma(M_s)\,dB_s-\int_0^{t\wedge T_{a,b}}\lambda\big(f(M_s)-u(M_s)\big)\,ds .
    \]
    Thus,
    \[
    \EE\left[\int_0^{T_{a,b}}\lambda\big(f(M_s)-u(M_s)\big)\,ds\right]=w(x)-\EE\big[w(M_{T_{a,b}})\big]=w(x)-w(a)\,\frac{b-x}{b-a}-w(b)\,\frac{x-a}{b-a}.
    \]
    In the end, by \cref{eq:ResolventMartingale}, for all $x\in(a,b)$,
    \[
    u(x)=w(x)+(u(a)-w(a))\,\frac{b-x}{b-a}+(u(b)-w(b))\,\frac{x-a}{b-a}.
    \]
    Thus $u$ is twice continuously differentiable on $(a,b)$ and, for all $x \in (a,b)$,
    \[
    u''(x)=w''(x)=-2g(x)=\frac{2\lambda}{\sigma^2(x)}\,(u(x)-f(x)).
    \]
    Since $a<b$ are arbitrary, the claim follows.

\section*{Acknowledgments}

This research was funded in whole or in part by the
Austrian Science Fund (FWF), Grants 10.55776/P36835 and 10.55776/P35519.
\end{proof}


\bibliographystyle{abbrv}
\bibliography{references.bib}

\end{document}